\documentclass[11pt,twoside]{article}
\usepackage{amssymb,mathrsfs,amsmath,amsfonts,amsthm,enumitem}
\usepackage{tikz}
\usepackage{float}
\usepackage[bookmarksnumbered,colorlinks,plainpages]{hyperref}
\hypersetup{linkcolor=brblue,anchorcolor=green,citecolor=brblue,urlcolor=brblue,
 pdftitle={Sharp Hardy Space Estimates and Almost Everywhere Convergence for Bochner–Riesz Means on Closed Riemannian Manifolds},pdfauthor={}}
\allowdisplaybreaks \numberwithin{equation}{section}
\renewcommand{\thefootnote}{\fnsymbol{footnote}}
\newtheorem{thm}{Theorem}[section]
\newtheorem{lem}[thm]{Lemma}
\newtheorem{prop}[thm]{Proposition}
\newtheorem{cor}[thm]{Corollary}
\theoremstyle{definition}
\newtheorem{defn}[thm]{Definition}
\newtheorem{rem}[thm]{Remark}
\newcommand{\nm}[3]{\lVert #1\rVert_{L^{#2}(#3)}}
\newcommand{\hn}[2]{\lVert #1\rVert_{H^p(#2)}}
\newcommand{\one}{\mathbf 1}
\newcommand{\dist}{\operatorname{dist}}
\newcommand{\supp}{\operatorname{supp}}

\newcommand{\dd}{\,d}
\newcommand{\eps}{\varepsilon}
\newcommand{\la}{\Lambda}
\newcommand{\R}{\mathbb R}
\newcommand{\Z}{\mathbb Z}
\newcommand{\BR}{B_R^\delta}
\newcommand{\BM}{B_*^\delta}
\newcommand{\crit}{\delta_n(p)}
\newcommand{\mx}{\delta_n^*(p)}
\newcommand{\vol}{dV_g}
\newcommand{\calL}{\mathcal L}
\newcommand{\calR}{\mathcal R}
\newcommand{\wh}{\widehat}
\newcommand{\ol}{\overline}
\newcommand{\rap}{O(\la^{-\infty})}
\newcommand{\ip}[2]{\langle #1,#2\rangle}
\DeclareMathOperator{\diam}{diam}
\definecolor{brblue}{RGB}{23,49,150}
\definecolor{brred}{RGB}{163,32,42}
\newcommand{\region}[5]{%
\begin{tikzpicture}[x=4.85cm,y=2.95cm,font=\small]
\fill[brblue!10] (0,#1)--(1,{1+#1})--(1,1.74)--(0,1.74)--cycle;
\fill[brred!10] (0,0)--(1,0)--(1,{1+#1})--(0,#1)--cycle;
\draw[->] (0,0)--(1.09,0) node[right]{$1/p$};
\draw[->] (0,0)--(0,1.81) node[above]{$\delta$};
\foreach \x/\lab in {0/1,.5/{3/2},1/2}
\draw (\x,0)--++(0,-.027) node[below]{$\lab$};
\node[left] at (0,0){$0$};
\node[left] at (0,#1){$#2$};
\draw[brred,densely dashed,thick](0,0)--(0,#1);
\draw[brblue,thick](0,#1)--(0,1.74);
\draw[brblue,thick,#3](0,#1)--(1,{1+#1}) node[pos=.54,sloped,above=2pt,font=\footnotesize]{$#5$};
\node[circle,draw=brblue,thick,fill=#4,inner sep=0pt,minimum size=4.2pt] at (0,#1) {};
\node[brblue] at (.26,1.50){Strong type};
\node[brred] at (.69,.36){No weak type};
\end{tikzpicture}}
\begin{document}
\baselineskip=15pt
\renewcommand{\arraystretch}{2}
\arraycolsep=1pt
\linespread{1.1}
\title{\bfseries\Large Sharp Bounds and Almost Everywhere Convergence of Bochner–Riesz Means on Closed Manifolds}
\newcommand{\authorblock}{%
	\begin{minipage}{\dimexpr\textwidth-2\tabcolsep\relax}
		\centering
		{\large\bfseries
			Jiecheng Chen\textsuperscript{1}\quad
			Dashan Fan\textsuperscript{1,2}\quad
			Shengrui Lin\textsuperscript{1,\ensuremath{\ast}}\quad
			Ziyao Liu\textsuperscript{3}\par}
		
		\vspace{0.8em}
		\small
		\textsuperscript{1}\,School of Mathematical Sciences,
		Zhejiang Normal University, Jinhua 321004, China\par
		
		\vspace{0.25em}
		\textsuperscript{2}\,Department of Mathematical Sciences,
		University of Wisconsin--Milwaukee,\\
		Milwaukee, WI 53211, USA\par
		
		\vspace{0.25em}
		\textsuperscript{3}\,General Education College (Department of Military and Physical Education),\\
		Jinhua University of Vocational Technology, Jinhua, Zhejiang 321016, China\par
		
		\vspace{0.65em}
		\renewcommand{\arraystretch}{1.12}%
		\begin{tabular}{@{}l@{\enspace}l@{\qquad}l@{\enspace}l@{}}
			\textit{J. Chen} &
			\href{mailto:jcchen@zjnu.edu.cn}
			{\nolinkurl{jcchen@zjnu.edu.cn}} &
			\textit{D. Fan} &
			\href{mailto:fan@uwm.edu}
			{\nolinkurl{fan@uwm.edu}}\\
			\textit{S. Lin} &
			\href{mailto:linshengrui@zjnu.edu.cn}
			{\nolinkurl{linshengrui@zjnu.edu.cn}} &
			\textit{Z. Liu} &
			\href{mailto:zyliu0604@163.com}
			{\nolinkurl{zyliu0604@163.com}}
		\end{tabular}
	\end{minipage}%
}
\author{\authorblock}
\date{}
\begingroup
\hypersetup{urlcolor=black}
\renewcommand{\arraystretch}{1}
\maketitle
\renewcommand{\thefootnote}{\ensuremath{\ast}}%
\footnotetext[1]{Corresponding author.}
\endgroup

\begin{center}
\begin{minipage}{15.2cm}\small
\textbf{Abstract}\quad
We study Bochner--Riesz means on smooth closed Riemannian
$n$-manifolds, $n\ge2$. For $0<p\le1$, the uniform $H^p\to L^p$ and $H^p\to L^{p,\infty}$
bounds hold precisely for $\delta>\delta_n(p)$ and $\delta\ge\delta_n(p)$,
respectively, where $\delta_n(p)=n/p-(n+1)/2$. At $\delta=\delta_n(p)$
the strong-type norm grows as $(\log R)^{1/p}$.
The maximal operator is bounded from $H^p$ to $L^p$ on every such
manifold if and only if $\delta\ge2/p-7/6$ for $n=2$ and
$\delta\ge n/p-n/2$ for $n\ge3$.
We determine the corresponding sharp almost everywhere convergence
range for $0<p<2$ and for $L(\log L)^\alpha$, $\alpha\ge0$.
At order zero, we construct continuous functions on tori with
spectral partial sums unbounded on sets of relative volume
arbitrarily close to one, for metrics arbitrarily close to the flat metric.
\end{minipage}
\end{center}

\section{Introduction}

Let $(M,g)$ be a smooth closed Riemannian manifold of dimension $n\ge2$
with volume measure $dV_g$. Write $P=\sqrt{-\Delta_g}$ and let $\{e_j\}_{j\ge0}$ be a complete
orthonormal system in $L^2(M)$ with
\[
 Pe_j=\lambda_j e_j,\qquad 0=\lambda_0\le\lambda_1\le\cdots.
\]
For $\delta\ge0$, $R>0$ and $f\in\mathcal D'(M)$, set
\[
 \BR f(x)=\sum_{\lambda_j<R}
 \left(1-\frac{\lambda_j^2}{R^2}\right)^\delta
 \ip{f}{e_j}e_j(x),\qquad
 \BM f(x)=\sup_{R>0}|\BR f(x)|.
\]
In particular, $B_R^0$ is the spectral projection associated with
$[0,R)$. On the flat torus, these are the spherical means of
Bochner~\cite{bo}. Put
\[
 \begin{gathered}
 h_p=\left|\frac1p-\frac12\right|,\qquad
 \delta_n(p)=\max\left\{nh_p-\frac12,0\right\},\qquad
 \sigma_n(p)=\frac{n-1}{2}h_p,\\
 q_c=\frac{2(n+1)}{n-1},\qquad q_c'=\frac{2(n+1)}{n+3}.
 \end{gathered}
\]

The Bochner--Riesz conjecture in the plane was proved by
Carleson and Sj\"olin~\cite{cjs} and
Fefferman~\cite{ff2}. See also~\cite{ff,dl,bou,bg,sbook,bhs}.
For closed manifolds, Sogge~\cite{sogge} proved the uniform
$L^p$ estimates when $\delta>\crit$ and
$p\in[1,q_c']\cup[q_c,\infty]$.
Christ and Sogge~\cite{cs}, Colzani and Travaglini~\cite{ct},
Seeger~\cite{see} and Tao~\cite{tao96} obtained the weak-type
endpoint estimates for $1\le p\le q_c'$.
Recently, Zhang~\cite[Theorem 1.1]{zh} proved that, on the class of
smooth closed $n$-manifolds,
\[
 \sup_{R>0}\|\BR\|_{L^p(M)\to L^p(M)}<\infty
 \quad\Longleftrightarrow\quad
 \begin{cases}
 \delta>\crit,&1\le p\le q_c'\ \text{or}\ q_c\le p\le\infty,\\
 \delta\ge\sigma_n(p),&q_c'<p<q_c.
 \end{cases}
\]
For $p<\infty$, weak type also holds at $\delta=\crit$ if
$1\le p\le q_c'$.

For $0<p\le1$, we use the atomic Hardy space $H^p(M)$; see
\cite{fs,coi,lat,cw,col}. In the Euclidean case, uniform bounds
on $H^p$ for $\delta>\crit$ follow from~\cite{sjo,stw}.
Colzani~\cite[Propositions 3.1 and 3.2]{col} obtained
\[
 \sup_{R>0}\|B_R^{\delta_n(p)}f\|_{L^{p,\infty}(M)}
 \lesssim\|f\|_{H^p(M)},\qquad 0<p<1,
\]
and the bound for $p=1$ follows from~\cite{cs}.
Our first result gives the sharp orders on each fixed manifold,
including the growth of the strong-type norm at the endpoint.

\begin{thm}\label{ord}
Let $M$ be a smooth closed $n$-manifold, $0<p\leq1$ and
$\delta\geq0$. Then
\begin{align*}
 \sup_{R>0}\|\BR\|_{H^p(M)\to L^p(M)}<\infty
 &\quad\Longleftrightarrow\quad \delta>\crit,\\
 \sup_{R>0}\|\BR\|_{H^p(M)\to L^{p,\infty}(M)}<\infty
 &\quad\Longleftrightarrow\quad \delta\geq\crit .
\end{align*}
Moreover,
\begin{equation}\label{log}
 \|B_R^{\delta_n(p)}\|_{H^p(M)\to L^p(M)}
 \sim(\log R)^{1/p},\qquad R\geq2 .
\end{equation}
\end{thm}


\begin{figure}[H]
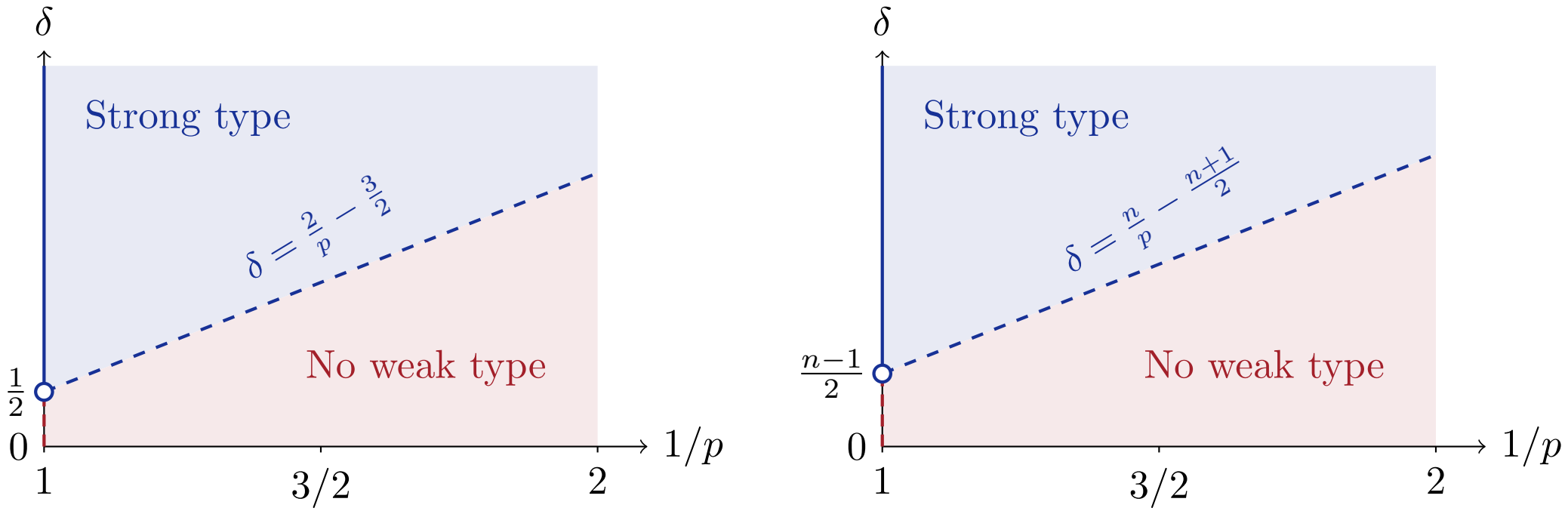
\centering
\setlength{\abovecaptionskip}{6pt}
\tikzset{every picture/.append style={yscale=.65}}
\region{.25}{\frac12}{dashed}{white}{\delta=\frac2p-\frac32}\quad
\region{.33333}{\frac{n-1}2}{dashed}{white}{\delta=\frac np-\frac{n+1}2}\\[-2pt]
\makebox[.47\linewidth]{(a) $n=2$}\makebox[.47\linewidth]{(b) $n\geq3$}
\caption{Uniform bounds for the Bochner--Riesz means on each fixed manifold.
On the dashed line $\delta=\delta_n(p)$, only the weak-type estimate holds.
Panel~(b) is drawn for $n=3$.}\label{fig1}
\end{figure}

For maximal Bochner--Riesz means on $\R^n$, we refer to
\cite{carb,lee,tao98,tao02,lw,gw,lw2} and the transference
theorem of Kenig and Tomas~\cite{kt}. In particular,
Li and Wu~\cite[Theorem 1.3]{lw2} obtained the sharp convergence
range in dimension two for $5/3\le p\le2$.
For $0<p<1$, Stein, Taibleson and Weiss~\cite{stw}
proved the $H^p(\R^n)\to L^{p,\infty}(\R^n)$ maximal
estimate at $\delta=\crit$; see~\cite{sat} for the weighted version.
The corresponding estimates on spheres and compact Lie groups
were studied in~\cite{ctw,clhp,bf}.

For general closed manifolds, see~\cite{heb,clsy,zh}.
For $0<p<2$, let
\[
 \delta_n^*(p)=
 \begin{cases}
 \max\{5h_p/4,\,2h_p-1/6\},&n=2,\\
 nh_p,&n\ge3.
 \end{cases}
\]
Zhang~\cite[Theorem 1.1]{zh} proved that $\delta\ge\mx$
is the sharp condition on the class of closed manifolds
for the strong-type $(p,p)$ estimate, $1<p<2$, and for the
weak-type $(1,1)$ estimate. At $p=2$ the sharp range is
$\delta>0$; for $2<p\le\infty$ it agrees with the range of
the nonmaximal means. We prove the corresponding sharp $H^p$
maximal estimate. When $0<p\le1$,
\[
 \mx=
 \begin{cases}2/p-7/6,&n=2,\\ n/p-n/2,&n\ge3.\end{cases}
\]

\begin{thm}\label{max}
Let $0<p\leq1$ and $\delta\geq0$. The following statements are equivalent.
\begin{enumerate}[label=\normalfont(\roman*)]
\item $\nm{\BM f}{p}{M}\le C\hn fM$ on every smooth closed $n$-manifold.
\item $\|\BM f\|_{L^{p,\infty}(M)}\le C\hn fM$ on every smooth closed $n$-manifold.
\item $\delta\geq\mx$.
\end{enumerate}
\end{thm}


\begin{figure}[H]
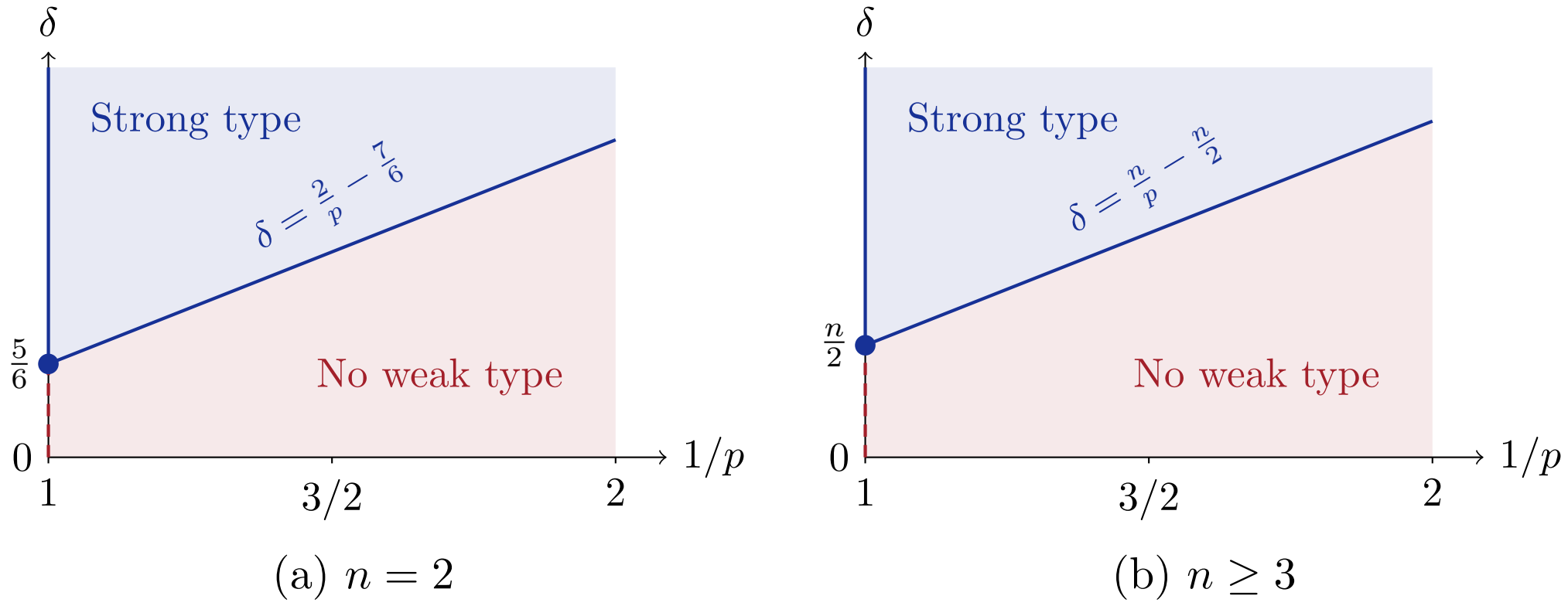
\centering
\setlength{\abovecaptionskip}{6pt}
\tikzset{every picture/.append style={yscale=.65}}
\region{.416667}{\frac56}{solid}{brblue}{\delta=\frac2p-\frac76}\quad
\region{.5}{\frac n2}{solid}{brblue}{\delta=\frac np-\frac n2}\\[-2pt]
\makebox[.47\linewidth]{(a) $n=2$}\makebox[.47\linewidth]{(b) $n\geq3$}
\caption{Maximal Bochner--Riesz estimates. The strong-type estimate holds
on every manifold at and above the solid line $\delta=\delta_n^*(p)$.
Below it, the weak-type estimate fails on some manifold.
Both lines extend to $1/p>2$.}\label{fig2}
\end{figure}

The almost everywhere convergence of Fourier series goes back to
Carleson~\cite{car} and Hunt~\cite{hunt}. For higher dimensional
spherical means and localization, see~\cite{crv,cso,mea}.
Stein~\cite{st61,st83} constructed divergent examples at
$\delta=(n-1)/2$; see also~\cite{sat2}.
For analogous results on compact Lie groups and spheres, we refer
to~\cite{cl,cf,cfz}.

Colzani~\cite[p.~151]{col} asked whether, for $0<p<1$,
the almost everywhere convergence at $\delta=\crit$ on spheres
and compact Lie groups extends to arbitrary compact manifolds.
Our estimates show a difference between the uniform and maximal
orders:
\[
 \delta_n^*(p)-\delta_n(p)=
 \begin{cases}1/3,&n=2,\\1/2,&n\ge3,\end{cases}
 \qquad 0<p\le1.
\]
We prove that almost everywhere convergence can fail for every
$0\le\delta<\mx$. To state the result, put
\[
 X^p(M)=
 \begin{cases}H^p(M),&0<p\le1,\\L^p(M),&1<p\le\infty,\end{cases}
 \qquad
 D_g(f,\delta)=\{x\in M:\limsup_{R\to\infty}|\BR f(x)|=\infty\}.
\]
By Theorem~\ref{max} and~\cite[Theorem 1.1(iii)--(iv)]{zh},
the means converge almost everywhere for all $f\in X^p(M)$
if $0<p<2$, $\delta\ge\mx$, or if $2\le p\le\infty$,
$\delta>0$. For $p<1$ the representative of $f$ is specified
in Section~\ref{upper}. At $\delta=0$, Zhang~\cite[Theorem
1.1(vi)]{zh} gave an $L^2$ counterexample. The next theorem
strengthens this to continuous functions.

\begin{thm}\label{ae}
Let $n\geq2$.
\begin{enumerate}[label=\normalfont(\roman*)]
\item
Let $0<p<2$ and $0\leq\delta<\mx$, where
\[
 \mx=\begin{cases}
 \tfrac{2}{p}-\tfrac76,& n=2,\quad 0<p<\tfrac{18}{13},\\
 \tfrac54(\tfrac1p-\tfrac12),&n=2,\quad\tfrac{18}{13}\leq p<2,\\
 n(\tfrac1p-\tfrac12),&n\geq3,\quad 0<p<2.
 \end{cases}
\]
Then there exist a smooth closed $n$-manifold $(M,g)$ and a
real-valued $f\in X^p(M)$ such that $|D_g(f,\delta)|>0$.
\item
For every $0<\eta<1$ and every $C^\infty$ neighborhood of the flat
metric on $\mathbb T^n$, there exist a metric $g$ in this neighborhood
and a real-valued $f\in C(\mathbb T^n)$ such that
\[
 |D_g(f,0)|>(1-\eta)|\mathbb T^n|,
\]
where both volumes are taken with respect to $g$.
\end{enumerate}
\end{thm}


\newcommand{\aepanel}[1]{%
\begin{tikzpicture}[x=4cm,y=4cm,font=\small]
\ifnum#1=2
 \def\boundary{(.5,0)--({13/18},{5/24})--(1.25,1)}
\else
 \def\boundary{(.5,0)--(1.25,1)}
\fi
\fill[brblue!10] (0,0)--\boundary--(1.25,1.15)--(0,1.15)--cycle;
\fill[brred!10] \boundary--(1.25,0)--cycle;
\draw[->] (0,0)--(1.34,0) node[right]{$1/p$};
\draw[->] (0,0)--(0,1.24) node[above]{$\delta$};
\foreach \x/\lab in {0/0,.5/{\frac12},1/1,1.25/{\frac54}}
 \draw (\x,0)--++(0,-.02) node[below]{$\lab$};
\ifnum#1=2
 \draw[gray,densely dotted] (0,{5/24}) node[left,black]{$\frac5{18}$}
 --({13/18},{5/24})--({13/18},0) node[below,black,yshift=-2pt]{$\frac{13}{18}$};
 \fill[brblue] ({13/18},{5/24}) circle(2pt);
 \def\level{5/8}\def\labelval{\frac56}
\else
 \def\level{2/3}\def\labelval{\frac n2}
\fi
\draw[gray,densely dotted] (0,{\level}) node[left,black]{$\labelval$}
 --(1,{\level})--(1,0);
\draw[brblue,thick] (0,1.15)--(0,0);
\draw[brblue,thick] \boundary;
\ifnum#1=2
 \path (.5,0)--({13/18},{5/24})
   node[pos=.43,sloped,above=5pt,brblue,fill=brblue!10,inner sep=1pt,font=\scriptsize]{$\delta=\frac{5}{4p}-\frac58$};
 \path ({13/18},{5/24})--(1.25,1)
   node[pos=.59,sloped,above=2pt,brblue,fill=brblue!10,inner sep=1pt,font=\footnotesize]{$\delta=\frac2p-\frac76$};
\else
 \path (.5,0)--(1.25,1)
   node[pos=.58,sloped,above=2pt,brblue,fill=brblue!10,inner sep=1pt,font=\footnotesize]{$\delta=\frac np-\frac n2$};
\fi
\draw[brred,thick,densely dashed] (0,0)--(1.25,0);
\node[brred,font=\footnotesize,above=2pt] at (.20,0){$\delta=0$};
\foreach \x in {0,.5} \draw[brred,thick,fill=white] (\x,0) circle(2pt);
\node[brblue] at (.5,.9){Convergence};
\node[brred,fill=brred!10,inner sep=1pt,font=\footnotesize,align=center] at (1.025,.205){Divergence\\example};
\end{tikzpicture}}
\begin{figure}[H]
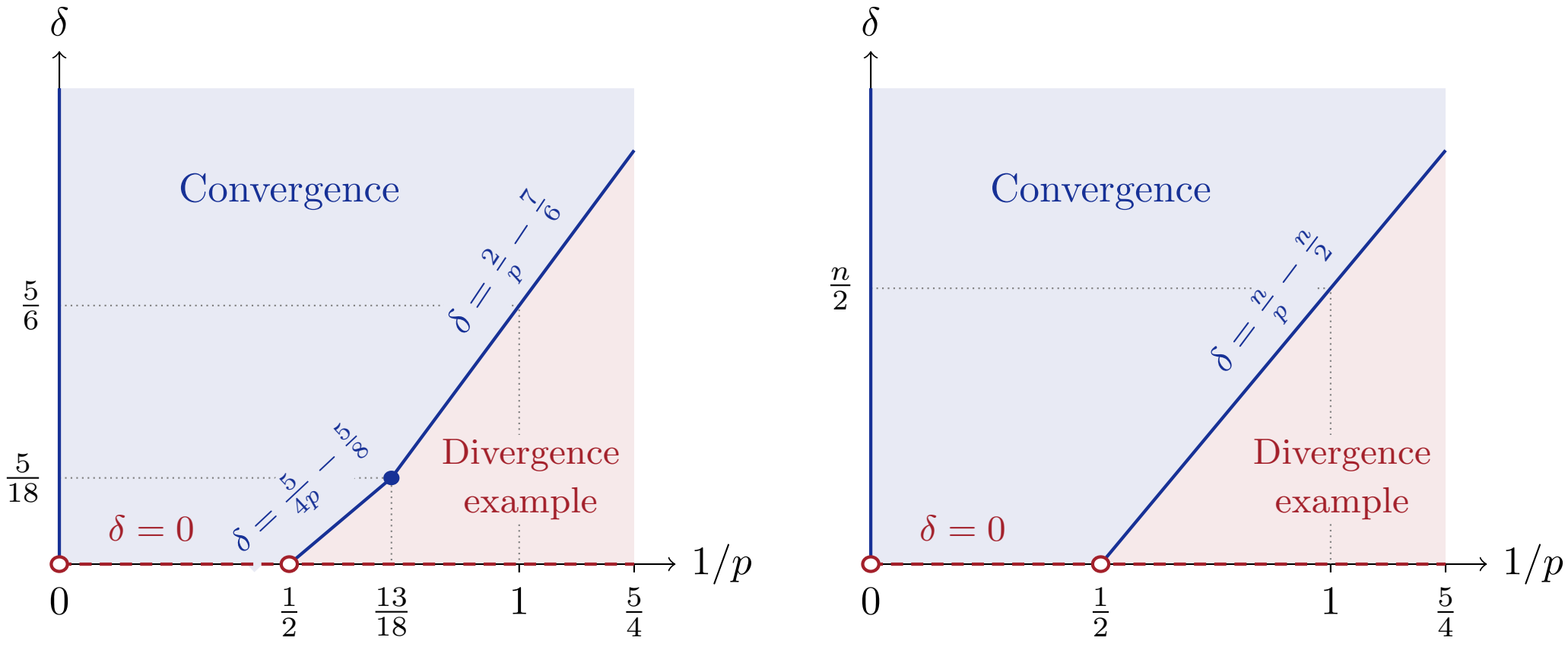
\centering
\setlength{\abovecaptionskip}{6pt}
\tikzset{every picture/.append style={yscale=.90}}
\aepanel{2}\quad\aepanel{3}\\[-2pt]
\makebox[.47\linewidth]{(a) $n=2$}\makebox[.47\linewidth]{(b) $n\geq3$}
\caption{Almost everywhere convergence on closed manifolds.
The blue region of convergence, including the solid boundary except
for the open circles, is given by Theorem~\ref{max} for $p\leq1$ and
by Zhang's maximal estimates~\cite{zh} for $p>1$.
Theorem~\ref{ae} gives examples of unbounded divergence in the red
region and on the entire axis $\delta=0$.
The sloping lines extend beyond $1/p=5/4$.}\label{fig:ae}
\end{figure}

At $p=1$ the critical order for $H^1$ is also the critical order
for each of the spaces
\[
 L(\log L)^\alpha(M)=\left\{f:\int_M |f|[\log(e+|f|)]^\alpha\,\vol
 <\infty\right\},\qquad 0\le\alpha<\infty .
\]
Indeed, for $p>1$,
\[
 L^p(M)\subseteq L(\log L)^\alpha(M)\subseteq L^1(M),
 \qquad \lim_{p\to1^+}\delta_n^*(p)=\delta_n^*(1).
\]
The sufficiency follows from~\cite[Theorem 1.1(v)]{zh} by
density; the necessity follows from Theorem~\ref{ae}(i).

\begin{cor}\label{cor:orlicz}
  Let $n\geq2$, $0\leq\alpha<\infty$ and $\delta\geq0$.
  Then $\BR f\to f$ almost everywhere as $R\to\infty$ for every
  smooth closed $n$-manifold $M$ and every $f\in L(\log L)^\alpha(M)$
  if and only if $\delta\geq\delta_n^*(1)$, where
  $\delta_2^*(1)=5/6$ and $\delta_n^*(1)=n/2$ for $n\geq3$.
    If $\delta<\delta_n^*(1)$, there exist such a manifold $M$ and a real-valued
  $f\in\bigcap_{0\leq\beta<\infty}L(\log L)^\beta(M)$
  such that $|D_g(f,\delta)|>0$.
\end{cor}

\begin{rem}
  The same conclusion holds for any Orlicz space $L^\Phi(M)$
  associated with a Young function $\Phi$ satisfying
  \[
  \lim_{t\to\infty}\frac{\log\Phi(t)}{\log t}=1,
  \]
  since in this case
  $L^p(M)\subseteq L^\Phi(M)\subseteq L^1(M)$ for every $p>1$.
\end{rem}

In Section~\ref{upper} we prove the Hardy space estimates by
atomic cancellation, finite propagation speed and spectral
cluster estimates, and obtain the logarithmic lower bound
from the local Weyl law. Section~\ref{avg} proves
Theorem~\ref{ae}(i) and the necessity in Theorem~\ref{max}.
For $n\ge3$ we use translations in Zhang's construction;
for $n=2$ we use a resolvent and a surface with prescribed
optical lengths. In Section~\ref{zero} we prove
Theorem~\ref{ae}(ii) using weighted approximate eigenfunctions.

Throughout, $A\lesssim B$ means $A\le CB$, and $A\sim B$ means
$A\lesssim B\lesssim A$, with constants independent of the scales.
In $A\lesssim_\eps B$ the constant may depend on $\eps$.
We write $A=O(\Lambda^{-\infty})$ if
$|A|\le C_N\Lambda^{-N}$ for every $N>0$, and
$A\lesssim\la^{o(1)}$ if $|A|\le C_\eps\la^\eps$ for every $\eps>0$
and all sufficiently large $\la$.
We use $\one_E$ for the characteristic function of $E$,
$d(x,y)$ for geodesic distance, $B(x,r)$ for a geodesic ball,
$|E|$ for Riemannian volume, $\exp_x$ for the exponential map,
and $\operatorname{inj}(M)$ for the injectivity radius.
For $B=B(x,r)$ write $\lambda B=B(x,\lambda r)$. Our conventions are
\[
 \langle f,g\rangle=\int_M f(x)\overline{g(x)}\,\vol(x),
 \qquad \wh f(\xi)=\int_{\R^n}e^{-ix\cdot\xi}f(x)\dd x.
\]

\section{Hardy space estimates}\label{upper}
We use the atomic definition of Colzani~\cite{col}. Put
$b=n(1/p-1)$ and $m=\lfloor b\rfloor+1$.
\begin{defn}
A regular $p$-atom $a$ is supported in a geodesic ball $B=B(z,r)$,
$0<r<\min(1,\operatorname{inj}(M)/10)$, and satisfies
\[
 \nm a\infty M\leq |B|^{-1/p},\qquad
 \int_B a(y)(\exp_z^{-1}y)^\alpha\,\vol(y)=0,\quad |\alpha|<m,
\]
in orthonormal coordinates on $T_zM$. An exceptional atom satisfies $\nm a\infty M\leq1$. We say that $f\in H^p(M)$ if
\[
 f=\sum_j c_j a_j\quad\text{in }\mathcal D'(M),\qquad
 \hn fM=\inf\Big(\sum_j|c_j|^p\Big)^{1/p}<\infty,
\]
where the infimum is taken over all such representations by $p$-atoms.
\end{defn}
Taylor's formula gives
$|\ip a\varphi|\lesssim r^{m-b}\|\varphi\|_{C^m(M)}$
for regular atoms. Thus $H^p(M)$ embeds continuously into
$\mathcal D'(M)$. Completeness follows by choosing a subsequence of a Cauchy sequence
whose successive differences have summable $p$th powers of their
quasi-norms. The corresponding atomic representations, chosen with
coefficient sums arbitrarily close to the infimum, yield a limit in $H^p(M)$.
In particular, each fixed $\BR$ is continuous from $H^p(M)$ to $C(M)$.

We use the same notation for an operator and its Schwartz kernel
when the meaning is clear from the context. For $\psi$ in a bounded family of even functions in $C_c^\infty(\R)$,
let $K^\psi_\la$ be the kernel of $\psi(P/\la)$. By
\cite[(3.2)]{zh}, for $\la\geq1$ and $L>0$,
\[
 |\nabla_y^j K^\psi_\la(x,y)|
 \lesssim_{j,L}\la^{n+j}(1+\la d(x,y))^{-L}.
\]
To obtain the derivative estimates, apply the case $j=0$ to
$v^{2k}\psi(v)$ to bound $(-\Delta_{g,y})^k K^\psi_\la$, and then use
interior elliptic estimates on balls of radius $c/\la$. For $a_\la=\psi(P/\la)a$,
Taylor's formula and $\nm a1M\lesssim r^{-b}$ give, for $1\leq q\leq\infty$,
\begin{equation}\label{atom}
 \nm{a_\la}qM\lesssim
 \begin{cases}
 \la^{n(1-1/q)}r^{-b}(\la r)^m,&\la r\leq1,\\
 r^{-n(1/p-1/q)},&\la r>1.
 \end{cases}
\end{equation}
In fact, in the first case the pointwise bound is
$C_L\la^n r^{-b}(\la r)^m(1+\la d(x,z))^{-L}$.
The second case follows from the uniform integral bounds for $K^\psi_\la$.

The part of the kernel near the diagonal is estimated separately from
the terms that require spectral cluster estimates. Let $\delta>0$
and let $\la\geq1$ and $N\geq2$ run over dyadic numbers.
Choose $\psi$ supported in $1/4<|v|<4$ and equal to one on
$1/2\leq |v|\leq3$. For $\la\leq R\leq2\la$, write, as in
\cite[(3.2)--(3.4)]{zh},
\begin{equation}\label{dec}
 \BR a=S_{R,\la}a+\sum_{N\geq2}(sR)^{-\delta}m_{sR}(sP)a_\la,
 \qquad s=N/\la .
\end{equation}
Here $S_{R,\la}$ is a uniformly smooth compactly supported multiplier
of $P/\la$, and
\[
 m_\rho(v)=\int e^{i\rho t}A_\delta(\rho,t)\cos(tv)\dd t,\quad
 \supp_t A_\delta\subset\{1/2\leq|t|\leq2\},\quad
 |\partial_\rho^j\partial_t^k A_\delta|\lesssim_{j,k}\rho^{-j}.
\]
For $F(v)=(1-v^2)_+^\delta$ and $|w|\geq1$, the asymptotic expansion is
$\wh F(w)=\sum_\pm e^{\pm iw}b_\delta(\pm w)$,
$|b_\delta^{(j)}(w)|\lesssim_j|w|^{-1-\delta-j}$.
A dyadic partition of $\wh F$ gives \eqref{dec}, with the low-frequency term and $F(P/R)(1-\psi(P/\la))$ included in $S_{R,\la}$.

Fix $s_0>0$ sufficiently small. Let $A_R$ denote the sum of $S_{R,\la}$
and the terms with $s<s_0$ in \eqref{dec}. Put $D_\delta=(n+1)/2+\delta$.
Finite propagation speed~\cite{cgt} and \cite[(3.9)]{zh} imply
\[
 |m_\rho(sP)(x,w)|\lesssim s^{-n}N^{(n-1)/2}\one_{\{d(x,w)\leq2s\}},
 \qquad N\leq\rho\leq2N .
\]
Composing with $\psi(P/\la)$ and differentiating its kernel, we get
\begin{align*}
 |\nabla_y^j A_R(x,y)|
 &\lesssim\la^{n+j}\sum_{N\geq1}N^{-D_\delta}
          (1+\la d(x,y)/N)^{-L}\\
 &\lesssim\la^{n+j}(1+\la d(x,y))^{-D_\delta},\qquad L>D_\delta .
\end{align*}
The sum includes the term $N=1$. When $d(x,y)>4s$, the bounds follow
from $d(w,y)\geq d(x,y)/2$ and the tail estimate for $K^\psi_\la$.
Consequently, if $d=d(x,z)>2r$, then
\begin{equation}\label{short}
 |A_Ra(x)|\lesssim r^{-b}\la^n\min\{1,(\la r)^m\}(1+\la d)^{-D_\delta}.
\end{equation}

For terms with $s\geq s_0$, we need one bound at a fixed radius
and another for the supremum over a dyadic interval.
\begin{lem}\label{long}
Let $s=N/\Lambda\geq s_0$ as in \eqref{dec}.
Then, uniformly for $N\leq\rho\leq2N$, we have
\begin{align}
 \nm{m_\rho(sP)a_\la}2M&\lesssim\la^{\crit},\label{fixed}\\
 \nm{\sup_{N\leq\rho\leq2N}|m_\rho(sP)a_\la|}2M
 &\lesssim \la^\kappa\nm{a_\la}qM,\label{moving}
\end{align}
where $(q,\kappa)=(18/13,5/18)$ for $n=2$ and $(2,0)$ for $n\geq3$.
\end{lem}
\begin{proof}
Write $\Pi_\ell=\one_{[\ell,\ell+1)}(sP)$. For $k\leq\rho\leq k+1$,
$\ell\leq v<\ell+1$, integration by parts yields
\[
 |\partial_\rho^j m_\rho(v)|\lesssim_L(1+|k-\ell|)^{-L},\qquad j=0,1.
\]
Since $\Pi_\ell a_\la=0$ for $\ell>4N$, the unit spectral cluster
estimate of Sogge~\cite{cluster} in the form~\cite[(3.6)]{zh} and \eqref{atom} give
\[
 \nm{\Pi_\ell a_\la}2M\lesssim\la^{(n-1)/2}\nm{a_\la}1M
 \lesssim\la^{(n-1)/2+b}=\la^{\crit}.
\]
Summation gives \eqref{fixed}. For $v=a_\la$ and $t\geq2$ the
fundamental theorem of calculus gives
\[
 \nm{\sup_{k\leq\rho\leq k+1}|m_\rho(sP)v|}tM
 \lesssim_L\sum_{\ell\leq4N}
 \frac{\|\Pi_\ell\|_{L^2(M)\to L^t(M)}\nm{\Pi_\ell v}2M}
 {(1+|k-\ell|)^L}.
\]
Taking the $\ell^t$ norm in $k$ and using orthogonality when $t=2$
gives the bound $\nm v2M$. In dimension $n=2$ we instead use $t=6$,
as in \cite[Lemma 3.1]{zh}.
Since $\|\Pi_\ell\|_{L^2(M)\to L^6(M)}\lesssim\la^{1/6}$,
interpolation of $v\mapsto(\Pi_\ell v)_{\ell\leq4N}$ between
$L^2\to\ell^2(L^2)$ and $L^{6/5}\to\ell^\infty(L^2)$ gives
\[
 \nm{\sup_{N\leq\rho\leq2N}|m_\rho(sP)v|}2M
 \lesssim\la^{1/6}\Big(\sum_{\ell\leq4N}\nm{\Pi_\ell v}2M^6\Big)^{1/6}
 \lesssim\la^{1/6+1/9}\nm v{18/13}M .
\]
\end{proof}

\begin{proof}[Proof of Theorem~\ref{ord}]
The critical weak-type bounds are already known.
For $0<p<1$ the estimate is due to
Colzani~\cite[Proposition 3.2]{col}. For $p=1$ it follows from
\cite{cs} and $H^1(M)\subset L^1(M)$. Let $\delta\geq\crit$.
For a regular atom, \eqref{fixed} gives
\[
 \nm{(\BR-A_R)a}2M\lesssim
 \la^{\crit}\sum_{N\geq s_0\la}N^{-\delta}\lesssim1.
\]
On $2B$, $|2B|^{1-p/2}\nm a2M^p\lesssim1$. On its complement,
\eqref{short} and $\min(1,t^m)\leq t^b$ give
\begin{align*}
 \int_{M\setminus2B}|A_Ra|^p\,\vol
 &\lesssim\int_M\la^n(1+\la d(x,z))^{-pD_\delta}\,\vol(x)\\
 &\lesssim 1+\sum_{0\leq j\leq\log_2(2+\la\diam M)}2^{j(n-pD_\delta)}
 \lesssim\begin{cases}1,&\delta>\crit,\\ \log(2+R),&\delta=\crit .\end{cases}
\end{align*}
Exceptional atoms are controlled by the $L^2$ contraction property of
$\BR$. Only finitely many eigenfunctions occur when $R<1$. The upper bounds
now follow by taking the infimum over all atomic representations in
\[
 \nm{\BR f}pM^p\leq\sum_j|c_j|^p\nm{\BR a_j}pM^p.
\]

For sharpness, we construct atoms whose means admit uniform lower
bounds on suitable subsets of concentric annuli.
Let $0\leq\delta\leq\crit$. Choose a nonzero nonnegative radial
$\varphi\in C_c^\infty(B(0,1/4))$ in $\R^n$ and set $a=(-\Delta)^k\varphi$
with $2k\geq m$. Then
\[
 \int v^\alpha a(v)\dd v=0\quad(|\alpha|<m),\qquad
 \wh a(\omega)=\int\varphi(v)\cos(v\cdot\omega)\dd v=c_0>0
 \quad(|\omega|=1).
\]
Let $K_\delta$ be the inverse Fourier transform of
$(1-|\xi|^2)_+^\delta$, with the open ball convention at zero order.
The Bessel formula and its large-argument asymptotic expansion give
\begin{align*}
 K_\delta(w)&=\frac{2^\delta\Gamma(\delta+1)}{(2\pi)^{n/2}}
 |w|^{-n/2-\delta}J_{n/2+\delta}(|w|),\\
 (K_\delta*a)(t\omega)&=c_{n,\delta}c_0t^{-D_\delta}
 \cos(t-\pi D_\delta/2)+O(t^{-D_\delta-1}).
\end{align*}
Here $J_\nu$ is the Bessel function of the first kind of order $\nu$.
The convolution asymptotic uses the expansion
$|t\omega-v|=t-\omega\cdot v+O(t^{-1})$ on $\supp a$.

Fix $z\in M$, write $\vol(\exp_z Y)=J_z(Y)\dd Y$ and set
\[
 x_R(u)=\exp_z(u/R),\qquad
 a_R(\exp_z Y)=R^{n/p}a(RY)J_z(Y)^{-1}.
\]
Extend the atom by zero. Then $\hn{a_R}M\lesssim1$, since the
Jacobian cancels in each moment integral. Let $E_\lambda=\one_{[0,\lambda)}(P)$.
By the local Weyl law~\cite{ch,hor}, uniformly for $0<s\leq1$,
$|v|\leq1$ and $|u|\leq R^{1/2}$,
\[
 R^{-n}E_{sR}(x_R(u),x_R(v))=
 (2\pi)^{-n}\int_{|\xi|<s}e^{i(u-v)\cdot\xi}\dd\xi
 +O(R^{-1}(1+|u|)^2).
\]
In the normal coordinates $X=u/R$ and $Y=v/R$, the phase is
$(X-Y)\cdot\xi+O(|X-Y|^2|\xi|)$. The unit coball at $Y$ changes by
$O(R^{-1})$ in volume, and the spectral remainder is
$O((1+sR)^{n-1})$. Integrating against $2\delta s(1-s^2)^{\delta-1}\dd s$
for $\delta>0$, or taking $s=1$ for $\delta=0$, gives
\[
 R^{-n/p}\BR a_R(x_R(u))=(K_\delta*a)(u)+O(R^{-1}(1+|u|)^2).
\]
Fix $0<\eta<1/(D_\delta+2)$. For dyadic $T_0\leq T\leq R^\eta/2$,
let
\[
 \Omega_T=\left\{u\in\R^n:T\leq |u|<2T,\;
 \left|\cos\left(|u|-\frac{\pi D_\delta}{2}\right)\right|
 \geq\frac12\right\}.
\]
For large $T_0$,
\[
 |x_R(\Omega_T)|\gtrsim(T/R)^n,\qquad
 |\BR a_R|\gtrsim R^{n/p}T^{-D_\delta}\quad\text{on }x_R(\Omega_T).
\]
Hence $\|\BR a_R\|_{L^{p,\infty}(M)}\gtrsim T^{n/p-D_\delta}$, which is
unbounded as $T\to\infty$ if $\delta<\crit$. At equality,
$\nm{\BR a_R}pM^p\gtrsim\sum_T1\gtrsim\log R$.
For $R$ in a bounded subinterval of $[2,\infty)$ the constant
function gives the lower bound in~\eqref{log}.
\end{proof}

\begin{proof}[Proof of Theorem~\ref{max}, (iii)$\Rightarrow$(i)$\Rightarrow$(ii)]
Let $\delta\geq\mx$. The cancellation in~\eqref{atom} allows us to
sum over dyadic intervals of radii even at $\delta=\mx$.
For the long-time terms, put $\gamma=n(1/p-1/q)$ with $q$ as in
Lemma~\ref{long}. Since $\mx=\gamma+\kappa$, \eqref{moving} and
\eqref{atom} give
\begin{align*}
 \sum_{\la\geq1}\sum_{N\geq s_0\la} N^{-\delta}
 \nm{\sup_{\rho\in[N,2N]}|m_\rho(sP)a_\la|}2M
 &\lesssim\sum_{\la\geq1}\la^{-\gamma}\nm{a_\la}qM\\
 &\lesssim\sum_{\la r\leq1}(\la r)^{m-b}
       +\sum_{\la r>1}(\la r)^{-\gamma}\lesssim1 .
\end{align*}
Here both sums are over dyadic scales. For the short-time terms, choose
$0<\eta<\min(m-b,D_\delta-n/p)$. By \eqref{short},
\[
 \sup_{R\geq1}|A_Ra(x)|\lesssim
 r^\eta\sup_{\la\geq1}\frac{\la^{n/p+\eta}}{(1+\la d)^{D_\delta}}
 \lesssim r^\eta d^{-n/p-\eta},\qquad d>2r.
\]
The integral of the $p$th power is bounded by $C\sum_{j\geq1}2^{-jp\eta}$.
The positive-order $L^2$ maximal estimate~\cite[Theorem 1.1(iv)]{zh}
controls the contribution on $2B$ as well as that of exceptional atoms,
and hence $\nm{\BM a}pM\lesssim1$.

If $f=\sum c_j a_j$, then
\[
 \int_M\sum_j|c_j|^p\big((\BM a_j)^p+|a_j|^p\big)\,\vol
 \lesssim\sum_j|c_j|^p .
\]
The inclusion $\ell^p\subset\ell^1$ ensures that the tails of
$\sum c_j\BR a_j$ tend to zero uniformly in $R$ almost everywhere.
Since each atom belongs to $L^2(M)$, density gives almost everywhere
convergence for its means. Consequently,
\[
 \nm{\BM f}pM\lesssim\hn fM,\qquad
 \lim_{R\to\infty}\BR f(x)=\sum_j c_j a_j(x)\quad\text{a.e.}
\]
Since the left-hand side of the limit identity is independent of the
atomic decomposition, the series on the right defines a unique
representative of $f$ up to a set of measure zero.
The inclusion $L^p(M)\subset L^{p,\infty}(M)$ gives (i)$\Rightarrow$(ii)
in Theorem~\ref{max}. We deduce (ii)$\Rightarrow$(iii) from
Theorem~\ref{ae}(i) at the end of Section~\ref{avg}.
\end{proof}

\newcommand{\xn}[2]{\lVert #1\rVert_{X^p(#2)}}
\section{Proof of Theorem~\ref{ae}(i)}\label{avg}
The proof of Theorem~\ref{ae}(i) uses an estimate valid in every
dimension, which permits averaging over a family of translates
outside a single exceptional set.
Fix $0<p<2$ and $0\leq\delta<\mx$.
Suppose, to the contrary, that
\begin{equation}\label{assume}
 \BM f<\infty\quad\text{a.e. on } M\quad\text{for every }f\in X^p(M)
\end{equation}
on every smooth closed $n$-manifold.
\begin{lem}\label{rand}
Fix $0<r<\min(p,1)$ and a probability space $(\mathcal C,\pi)$.
Suppose that $M$ satisfies~\eqref{assume}. For every $\eta>0$ there
exists a constant $C_\eta$ such that for every measurable family
$(v_c)_{c\in\mathcal C}$ with $\xn{v_c}M\leq1$, there is a measurable
set $E\subset M$ with $|E|<\eta$ such that
\[
 \int_{M\setminus E}\int_{\mathcal C}|\BM v_c(x)|^r\dd\pi(c)\,\vol(x)\leq C_\eta .
\]
\end{lem}
\begin{proof}
Write $T=B_*^\delta$. The supremum can be restricted to positive
rational radii by left continuity. For any $\gamma>0$, the closed sets
$\{v:|\{Tv>j\}|\leq\gamma\}$ cover $X^p(M)$. By the Baire category theorem, one
of them contains a ball $B(v_0,\rho)$. For $\xn vM\leq1$, subadditivity
gives
\[
 \left|\{Tv>4j/\rho\}\right|
 \leq|\{T(v_0+\rho v/2)>j\}|+|\{Tv_0>j\}|\leq2\gamma .
\]
Since $\gamma>0$ is arbitrary, we obtain
\[
 \lim_{A\to\infty}\sup_{\xn vM\leq1}|\{Tv>A\}|=0 .
\]
Let $c_j,\sigma_j,Y_j$, $1\leq j\leq N_0$, be mutually independent
random variables. Each $c_j$ has law $\pi$, each $\sigma_j$ is a
symmetric random sign, and $\Pr(Y_j>t)=\min(1,t^{-r})$ for $t>0$.
Set $d_j=N_0^{-1/r}Y_j$ and $v=\sum_j\sigma_jd_jv_{c_j}$.
Conditional on the centers and the values of $d_j$, we have
$\mathbb E_\sigma\xn vM^p\leq\sum_j d_j^p$.
For $p\leq1$ this follows from the atomic quasi-norm. For $1<p<2$,
\[
 \mathbb E_\sigma|v(x)|^p
 \leq(\mathbb E_\sigma|v(x)|^2)^{p/2}
 =\left(\sum_j d_j^2|v_{c_j}(x)|^2\right)^{p/2}
 \leq\sum_j d_j^p|v_{c_j}(x)|^p ,
\]
and integration gives the assertion. Hence for $K\geq1$,
\[
 \Pr(\xn vM>K)\leq\Pr(\max_j d_j>K)
 +K^{-p}\sum_j{\mathbb E}(d_j^p\one_{\{d_j\leq K\}})\lesssim K^{-r}.
\]
The resulting bound implies $\mathbb E|\{Tv>A\}|\to0$, uniformly in
$N_0$ and in the family.
If $\max_j d_jTv_{c_j}(x)>A$, let $j$ be the first index for which
$d_jTv_{c_j}(x)>A$. With all other signs fixed, at least one choice
of $\sigma_j$ gives $Tv(x)>A$ by the triangle inequality. Setting
$H(x)=\int_{\mathcal C}|Tv_c(x)|^r\dd\pi(c)$, we obtain
\[
 \Pr(Tv(x)>A)\geq\tfrac12\left[1-
 \left(1-\int_{\mathcal C}\min\left(1,\frac{|Tv_c(x)|^r}{N_0 A^r}\right)\dd\pi(c)\right)^{N_0}\right].
\]
By monotone convergence,
$\liminf_{N_0\to\infty}\Pr(Tv(x)>A)\geq(1-e^{-H(x)/A^r})/2$.
Integration and Fatou's lemma give $|\{H>A^r\}|<\eta$ for large $A$.
\end{proof}

Application of Lemma~\ref{rand} requires estimates for the
$X^p$ norm of the translated functions.
For $1<p<2$ set $m=0$, and for $0<p\leq1$ retain the
integer $m$ of Section~\ref{upper}. In a flat ball $O$ write $z=(z',t)$. Let $L_j\in[1,\la]$,
$D=\prod_{j=1}^n L_j$ and $z_c\in O$. Suppose that $v_c$ is smooth,
supported in a fixed compact subset of $O$, and
\[
 |\partial_t^j v_c(z)|\lesssim_{H}\la^j\sqrt D
 (1+\textstyle\sum_i L_i|z_i-z_{c,i}|)^{-H},\qquad 0\leq j\leq m.
\]
For $f_c=(i\la)^{-m}\partial_t^m v_c$ we have
\begin{equation}\label{localized}
 \nm{f_c}2M\lesssim1,\qquad \xn{f_c}M\lesssim D^{-h_p}.
\end{equation}
For $p>1$ integration gives $\nm{v_c}pM^p\lesssim D^{p/2-1}$.
For $p\leq1$, decompose $v_c$ using a smooth partition of unity
subordinate to cubes of side $\la^{-1}$ before differentiating.
Each differentiated summand has vanishing moments up to
degree $m-1$. Its atomic coefficient is bounded by
$C_H\sqrt D\,\la^{-n/p}$ times the weight above evaluated at the
center. The sum of the $p$th powers is at most
$C D^{p/2}\la^{-n}\la^n/D=D^{-ph_p}C$.

\subsection{Higher dimensions}\label{higher}
We use separation and mass estimates for two exponential sums.
We use the estimates of~\cite[Section 5.1]{zh} in a form applicable
to both choices of the frequency interval. Let $N$ be a large multiple of $40$.
For $Q=N^d$, let $\mathcal A_Q$ consist of the integers with $d$
digits in $(N/10,N/8)$ in base $N$, and set $\mathcal D_Q=\mathcal A_Q+\mathcal A_Q$.
Write $\check q$ for reversal of $d$ digits. For powers $A\geq B$ of $N$ put
\[
 Q_1=A,\quad Q_2=B,\quad d_1(q)=\frac{\gamma_0 q}{4AB},\qquad
 d_2(q)=\frac{\gamma_0\check q}{B},\quad \gamma_0=\rho/100,
\]
where $\rho>0$ is a small fixed constant. Choose $0\leq\psi\in
C_c^\infty(0,1/32)$ equal to one on a subinterval. Define
\[
 p_{i,q}=\frac{\#\{(a,b)\in\mathcal A_{Q_i}^2:a+b=q\}}{Q_i},
 \quad \Psi_{i,s}(y)=\sum_{q\in\mathcal D_{Q_i}}p_{i,q}e^{isd_i(q)}
                   \psi(Q_i y-q),\quad a_i=|\Psi_{i,s}|.
\]
Thus $a_i$ is independent of $s$ and
$\|\partial_y^j a_i\|_\infty+\|\partial_y^j\Psi_{i,s}\|_\infty\lesssim_j Q_i^j$.
In what follows $I=[\la,\la+J]$, $J\leq\la$, $AB/J=o(1)$, $B/V=o(1)$,
and $A,B\leq\la$. For fixed $|\beta_i|\lesssim V^{-1}$,
\begin{equation}\label{sums}
 \int_I|\wh{\Psi_{1,s}}(s\beta_1)\wh{\Psi_{2,s}}(s\beta_2)|\dd s
 \lesssim J/(AB).
\end{equation}
In fact, since addition has no carries,
\[
 \wh{\Psi_{i,s}}(v)=\wh\psi(v/Q_i)
 \left(Q_i^{-1}\sum_{a\in\mathcal A_{Q_i}}e^{i(sd_i(a)-va/Q_i)}\right)^2.
\]
The frequencies in the product before squaring are
\[
 \frac{(\gamma_0-4B\beta_1)a}{4AB}+
 \frac{\gamma_0\check b-\beta_2 b}{B}.
\]
For distinct $b$ the frequencies are separated by $\gtrsim B^{-1}$,
whereas for equal $b$ and distinct $a$ their separation is
$\gtrsim(AB)^{-1}$. Majorizing $\one_I$
by a Schwartz function of $(s-\la)/J$ with compact Fourier support
leaves only the diagonal terms.

Let $y_*=9/40$, $\Phi(y)=y_*+\sqrt N(y^2-y_*^2)$, and take
$0\leq b_0\in C_c^\infty(\R)$ supported where $y,\Phi(y)\in(\tfrac{1}{5},\tfrac{1}{4})$
and equal to one where both belong to $[\tfrac{21}{100},\tfrac{6}{25}]$.
Given $\nu>0$, we can choose $N$ so large that
\begin{equation}\label{mass}
 \int a_1(y_1)a_2(y_2)\dd y_1\dd y_2\gtrsim\la^{-\nu},\qquad
 \int b_0(y)a_1(y)a_2(\Phi(y))\dd y\gtrsim\la^{-\nu}.
\end{equation}
Here we assume $A>B$ in the second estimate. For the first
estimate, integrate each sum, using
$\int a_i=Q_i^{-2}|\mathcal A_{Q_i}|^2\int\psi$.
For the second, start
with $|y-y_*|<c/\sqrt N$ and use successively
\[
 Ny,\ N\Phi(y),\ N^2y,\ N^2\Phi(y),\ldots, By,\ B\Phi(y),\ NBy,\ldots,Ay
\]
in the indicated order. At each step retain the preimages of all complete integer
translates of $(\tfrac{11}{50},\tfrac{23}{100})$, using a plateau of $\psi$ instead at
$B\Phi(y)$ and $Ay$. Successive derivative ratios are $\gtrsim\sqrt N$.
A fixed fraction of the length is retained at each step, and each
selected digit has at least $cN$ representations as a sum. The total loss is at most
$C^{\log_N(AB)}$ up to a fixed factor. This proves \eqref{mass}.

We use $0\leq\mu\in C_c^\infty(0,1)$ with $\int\mu=1$ and write
$\mu_s=J^{-1/2}\mu((s-\la)/J)$. In each case the exponents defining
the scales are rational and we take a subsequence of powers of $N$
so that all required digit lengths are integers.

Suppose first that $n\geq3$, so that $0\leq\delta<nh_p$.
In this case the two factors in~\eqref{sums} correspond to the two
transverse coordinates used in the exit chart. Fix $0<r<\min(p,1)$ and let $1=\theta/r+(1-\theta)/2$.
Choose a positive rational $\eps<1/12$ with
$7\eps/4<\theta(nh_p-\delta)$ and put
\[
 J=\la,\quad V=\la^{(1+\eps)/2},\quad A=B=\la^{1/2-\eps},
 \quad k=s\rho/V,\quad L_0=\la^{(1-\eps)/2}.
\]
Take $\nu=\eps/4$ in \eqref{mass} and set $m_*=\int a_1\int a_2$.
Let $\pi$ have a smooth compactly supported probability density in a
small neighborhood of $(1/32,0)$ in $\R^2$. For $c=(c_1,c_2)\in \mathcal C=\supp\pi$, write
$y=(y_1,y_2,w')\in\R^{n-1}$, $\Omega(y)=(y,\sqrt{1-|y|^2})$ and
\[
 X_i(x_i)=\sqrt{k/(2\pi)}\int e^{ik(x_i-c_i)y_i}\Psi_{i,s}(y_i)\dd y_i.
\]

\begin{lem}\label{highprop}
There exists a smooth closed $n$-manifold with a flat ball $O$
and an exit chart with coordinates $(t,x_1,x_2,w')$. Fix a suitable
cutoff $m_0$ in this chart. There also exist a real-valued even
function $\chi\in C_c^\infty(\R)$, a time $T\sim\log\la$ and a scalar
$\nu_\la$ of modulus one, all independent of $c$, such that, with
$Q_s=e^{-iTP}\wh\chi(P-s)$ and $W_{s,c}=m_0 e^{ist}X_1X_2$,
\begin{equation}\label{back}
 \int_I\mu_s Q_s^*W_{s,c}\dd s
 =\nu_\la\int_I\mu_s H^0_{s,c}\dd s+O_{L^2(O)}(\la^{-\eps/2}),
\end{equation}
where
\[
 H^0_{s,c}(z)=s^{(n-1)/2}\int e^{isz\cdot\Omega(y)-ik(c_1y_1+c_2y_2)}
          b(y)a_1(y_1)a_2(y_2)\dd y .
\]
Here $b$ is smooth, nonnegative and supported in $|y|<2/5$, with
$\int b(y)\dd w'\gtrsim1$ on the two digit supports. For $n=3$
the $w'$ variable is omitted.
\end{lem}

\begin{proof}
We use the construction of~\cite[Sections 5.5--5.9]{zh} with the
parameters in the third row of~\cite[(5.1)]{zh}, allowing the translation
parameter to vary in both channels. The initial phases are $G_i=-\rho c_i y_i/V$.
Let $Y=Y(y_i)$ denote the angular variable obtained
after the preceding transformations in the $i$th channel,
and write $Y'=\partial Y/\partial y_i$.
If $c_i$ is replaced by $c_i+\Delta c_i$, then,
in the notation of \cite[(5.24)]{zh},
the ray coordinate changes by $-\Delta c_i/(VY')$,
whereas the angle remains unchanged. Along the digit maps
$Y'\geq1/(4B)$, so this change is $O(B/V)=o(1)$. Along the final
dilations it is at most $|\Delta c_i|$. Choose the parameter support
inside the fixed margins of the first exit and the central opening
of the second strip. On the latter strip only the last visit is cut
off at the exit, as in the untranslated case. Each phase acquires the initial addition exactly once.
The numbers of rectangles, the traversal times and the factors $-i$ in \cite[(5.27)]{zh} are unchanged.

Let $u_{i,s}$ be the two surface solutions in \cite[Lemma 5.5]{zh}.
Following \cite[(5.42)--(5.44)]{zh}, choose fixed smooth cutoffs
$\vartheta_1,\vartheta_2$ supported near $1/32$ and $0$, respectively,
with $\vartheta_i=1$ near the projection of $\mathcal C$ onto the $c_i$-axis.
Let $\chi_+$ decrease from one to zero on the final exit collar and set
\[
 m_0(t,x_1,x_2,w')=-\chi_+'(t)\vartheta_1(x_1)\vartheta_2(x_2)\psi_1(w').
\]
For $n=3$ we omit $w'$ and take $\psi_1=1$. We use
\[
 h_1=e^{-ikc_2y_2}a_2(y_2)\psi_1(w'),\qquad
 h_2=\vartheta_1(x_1)X_1(x_1)\psi_1(w').
\]
Here $\psi_1\geq0$ is supported in $|w'|<1/8$ and has positive integral.
Since $A+k\lesssim L_0$, Plancherel gives
$\|\partial^\alpha h_i\|_2\lesssim_\alpha L_0^{|\alpha|}$.
By \cite[(5.41)--(5.43)]{zh},
\[
 \|\mu_s u_{i,s}\Delta h_i/(2s)\|_{L^2(ds\,dV_g)}
       \lesssim (L_0^2/\la)\log\la.
\]
On the region connecting the two pieces, write the metric as
$dr^2+g_r$ and put $J_g=\sqrt{\det g_r}$. If $a$ denotes the angular
amplitude, then
\[
 \calL_s(e^{isr}J_g^{-1/2}a)
   =-\frac{e^{isr}}{2is}\Delta_g(J_g^{-1/2}a),\qquad
 \calL_s=\frac{P^2-s^2}{2is}.
\]
Here $2\partial_r(J_g^{-1/2})+J_g^{-1/2}\partial_r\log J_g=0$.
The transverse derivatives of the translated factor are bounded by
$C_j k^j$ and those of $a_i$ by $C_j A^j$. Thus the last expression
is $O_{L^2}(L_0^2/s)$ on the fixed connecting region.
At the first connection the half-density in~\cite[(5.45)]{zh}
gives \[ b=(2\pi)^{-(n-1)/2}
(\det((\partial_y\Omega)^\top\partial_y\Omega))^{1/4}\psi_1\]
with a cutoff equal to one on the supports. At the second connection
the end with no angular integration in \cite[(5.46)]{zh} is now
\[
 e^{ist-ikc_2y_2}a_2(y_2)h_2
 =e^{ist}\vartheta_1 X_1h_1.
\]
The leading terms from the cutoffs $\chi_+$ and $1-\chi_+$ are
$\mp\chi_+'e^{ist-ikc_2y_2}a_2h_2$, so their sum vanishes. The stationary phase remainder
in \cite[(5.47)]{zh} is $O_{L^2}(L_0^2/\la)$ also after $s^{-1}\partial_t$.
The error in replacing the exit wave by $e^{ist}X_i$ is
$O_{L^2}(\la^{-\eps})$ since $s/V^2=O(\la^{-\eps})$.
The initial center is now $(\rho c_1/V,\rho c_2/V,0,\ldots,0)$.
The negative initial phase on the entrance cutoff in
\cite[Section 5.9]{zh} stays bounded away from zero.

Let $H_s$ be the sum of the localized solutions, which equals
$\nu_\la H^0_{s,c}$ on $O$. The preceding estimates and the Fourier
transform in $s$ yield
\[
 \|\wh{\mu\calL H}(t)-\wh{\mu W}(t-T)\|_{L^2((0,\infty)\times M)}
 \lesssim\la^{-\eps}\log\la .
\]
In this formula $\mu H$ means $\mu_s H_s$. The phases in $H_s,W_{s,c}$
divided by $s$ are $O(T),O(1)$, respectively. In
$\wh{\mu H}(0)=2\int_0^\infty\cos(tP)\wh{\mu\calL H}(t)\dd t$
use \cite[(5.13)--(5.14)]{zh} to restrict to $0<t<CT$ and insert
$\chi(t-T)$ on the translated term, with $\chi=1$ on a sufficiently
large fixed interval. The error is $O_{L^2}(\sqrt T\,\la^{-\eps}\log\la)$.
The multiplier $\wh\chi(P+s)$ is rapidly decreasing. This proves
\eqref{back}.
\end{proof}

To use~\eqref{back}, we pair it with a translated function and bound
the contribution from a measurable set $E$. Define $v_c$ by
\[
 \wh{v_c}(\lambda\Omega(y))=\la^{-n/2}\psi_*(\lambda/\la,y)
 e^{-i\lambda\rho c\cdot(y_1,y_2)/V},
\]
where $\psi_*$ is a smooth cutoff supported
in a slightly larger coordinate patch and equal to one on the
required support for $1\leq\lambda/\la\leq2$. Put
$f_c=(i\la)^{-m}\partial_{z_n}^m(\chi_O v_c)$, where $\chi_O$ equals
one near zero and is supported in $O$. Before spatial truncation the translation is exact. By \eqref{localized}, $\xn{f_c}M\lesssim\la^{-nh_p}$.
Set
\[
 \mathcal I(F)=\iint\mu_s\ip{\one_F W_{s,c}}{Q_s f_c}\dd s\dd\pi(c).
\]
The phases cancel by Lemma~\ref{highprop} and \eqref{back}, giving
\[
 |\mathcal I(M)|\geq c m_*\la^{-n/2}\int\mu_s s^{(n-1)/2}\dd s
       -C\la^{-\eps/2}\gtrsim m_* ,
\]
since $(s\Omega_n/\la)^m\gtrsim1$ on the support.

For $v=(v_1,v_2)$ in the digit supports, let
$g_{s,v}=\int e^{ikc\cdot v} f_c\dd\pi(c)$. We claim
\[
 \nm{Q_s g_{s,v}}2M^2
 \lesssim\int_{\R^n}(1+\bigl|\,|\xi|-s\,\bigr|)^{-L}|\wh{g_{s,v}}(\xi)|^2\dd\xi
 \lesssim J^{-1}k^{-2}.
\]
For the first inequality majorize $|\wh\chi(t)|^2$ by
$C_L\sum_{j\in\Z}(1+|j|)^{-L}\beta(t-j)$ with $\beta$ even,
nonnegative, Schwartz, bounded below on $[-1,1]$ and with sufficiently
small Fourier support. Add the majorants at $\lambda\pm s$.
Finite propagation identifies the quadratic form on the smaller
flat ball with its Euclidean counterpart. For the second inequality,
the error caused by the spatial cutoff is $\rap$ in $L^2$. The angular factor in
$\wh{g_{s,v}}$ is bounded by
$C_L(1+|\lambda\rho(y_1,y_2)/V-kv|)^{-L}$.
By taking a larger exponent in the radial weight, we may absorb
the error from replacing $\lambda$ by $s$. The two angular integrations give
$O(k^{-2})$.

Inserting the expressions for $X_1,X_2$ and using the conjugate
linearity of the inner product in its second argument, we get
\[
 \mathcal I(E)=\int_I\frac{k\mu_s}{2\pi}\int_{\R^2}
 \Psi_{1,s}(v_1)\Psi_{2,s}(v_2)
 \ip{\one_E m_0e^{ist+ik(x_1v_1+x_2v_2)}}{Q_s g_{s,v}}\dd v\dd s.
\]
Cauchy--Schwarz and $\int a_1\int a_2=m_*$ give
\[
 |\mathcal I(E)|\lesssim |E|^{1/2}m_*\int\mu_s k J^{-1/2}k^{-1}\dd s
 \lesssim |E|^{1/2}m_* .
\]
By \eqref{sums}, $\int\mu_s|W_{s,c}|\dd s\lesssim k\sqrt J/(AB)
\lesssim\la^{3\eps/2}$, where $k$ can be evaluated at $s=\la$.
Thus, for $F_c=\sup_{s\in I}|Q_s f_c|$ and $|E|<\eta_0$ sufficiently small,
\begin{equation}\label{hilo}
 \int_{M\setminus E}\int F_c\dd\pi\,\vol\gtrsim\la^{-7\eps/4}.
\end{equation}
The one-dimensional Sobolev inequality and the spectral theorem give
\begin{align*}
 \nm{F_c}2M^2
 &\lesssim\sum_{j=0}^1\int_\R\nm{\partial_s^j Q_s f_c}2M^2\dd s\\
 &=\nm{f_c}2M^2\sum_{j=0}^1\|(\wh\chi)^{(j)}\|_{L^2(\R)}^2\lesssim1 .
\end{align*}
The integral representation in the proof of~\cite[(4.1)]{zh}
relates this supremum to the maximal means, allowing us to apply
Lemma~\ref{rand}. With $u_+=\max(u,0)$ the representation gives
a kernel $K_T$ satisfying
\begin{align*}
 Q_s f_c&=\frac{e^{-iTs}}{\Gamma(1+\delta)}
   \int_{-s}^{\infty}K_T(u)(s+u-P)_+^\delta f_c\dd u,\\
 \int_\R(1+u_+)^\delta |K_T(u)|\dd u&\lesssim(1+T)^{1+\delta}.
\end{align*}
The positive expansion in~\cite[(4.2)]{zh} and the beta integral
in~\cite[(2.1)]{zh} give
$|(R-P)_+^\delta f_c|\le R^\delta\BM f_c$.
Since $f_c$ is smooth, its spectral expansion is absolutely convergent
and the preceding integral yields pointwise
\[
 F_c\lesssim\la^\delta(1+T)^{1+\delta}\BM f_c .
\]
Lemma~\ref{rand} gives a set $E$ as above with
$\|F_c\|_{L^r((M\setminus E)\times\mathcal C)}
\lesssim\la^{\delta-nh_p}(1+T)^{1+\delta}$, using $dV_g\,d\pi$.
For $1=\theta/r+(1-\theta)/2$, H\"older's inequality contradicts
\eqref{hilo} since $7\eps/4<\theta(nh_p-\delta)$. Thus
\eqref{assume} fails for $n\geq3$.

\subsection{Surfaces}\label{complex}
For the surface case of Theorem~\ref{ae}(i), fix $0<p<2$ and
$0\leq\delta<\delta_2^*(p)$. The metric is varied conformally. For real values of the parameter, the maximal
Bochner--Riesz operator controls the resolvent. For purely imaginary values of the parameter, an absorption term
in the resolvent equation allows us to separate the rays.
Let $O$ and $Z$ be disjoint relatively compact open sets in two
flat charts of a closed surface. The metric and a nonnegative
$a\in C^\infty(M)$ vanishing near $\ol O\cup\ol Z$ will be chosen
below. Set $L=-\Delta_g$, $\tau=1/\log\la$, $\zeta=s+i\tau$ and
\[
 \calR_b(s)=\frac{-i\zeta}{\pi}[L-\zeta^2(1+ba)]^{-1},
 \qquad |b|\leq b_*,\quad\operatorname{Im} b\geq0,\quad b_*\|a\|_\infty<1/2 .
\]
For large $\la$, $\operatorname{Im}(\zeta^2(1+ba))\geq s\tau$.
The inverse depends holomorphically on $b$ and has operator norm
at most $(s\tau)^{-1}$ on $L^2(M)$. Elliptic regularity and $H^2_{\rm Sob}(M)\subset C(M)$
give $\|\calR_b(s)\|_{L^2(M)\to C(M)}\lesssim\la^{C_0}$.

As in Section~\ref{avg}, let $(\mathcal C,\pi)$ be a probability
space. All product spaces involving $\mathcal C$ are endowed
with the product measure $dV_g\,d\pi$.
\begin{lem}\label{trans}
Suppose \eqref{assume} holds for the real metrics $g_b=(1+ba)g$,
$|b|\leq b_*$. Let $f_c$ be a smooth family supported in $O$ with
$\nm{f_c}2M\lesssim1$ and $\|f_c\|_{X^p(M,g_b)}\lesssim\la^{-d_0}$.
For $0<r<\min(p,1)$ and $\gamma>0$ there is a fixed $\kappa\in(0,b_*)$
such that, for every $\eta>0$ and all large $\la$, some $E\subset Z$
with $|E|<\eta$ satisfies
\begin{equation}\label{small}
 \|\sup_{s\in I}|\calR_{i\kappa}(s)f_c|\|_{L^r((Z\setminus E)\times\mathcal C)}
 \lesssim \la^{\delta-d_0+\gamma}.
\end{equation}
\end{lem}
\begin{proof}
For real $b$, $-\Delta_{g_b}=(1+ba)^{-1}L$ and $af_c=0$.
The identity
\[
 (t-\zeta^2)^{-1}=(1+\delta)\int_t^\infty
       \frac{(x-t)^\delta}{(x-\zeta^2)^{2+\delta}}\dd x,\qquad t\geq0,
\]
follows from the beta integral by analytic continuation. Applying
the spectral theorem and taking absolute values gives
\[
 \sup_{s\in I}|\calR_b(s)f_c|
 \lesssim\la^\delta\tau^{-1-\delta}B_{*,g_b}^\delta f_c.
\]
Indeed, $\int_0^\infty x^\delta|x-\zeta^2|^{-2-\delta}\dd x
\lesssim \la^{\delta-1}\tau^{-1-\delta}$.

Put
\[
 H_b(z)=\left(\int_{\mathcal C}\sup_{s\in I}
 |\calR_b(s)f_c(z)|^r\dd\pi(c)\right)^{1/r}.
\]
For each $z$, the function $\log H_b(z)$ is subharmonic in the
parameter. This follows by first restricting the supremum to finitely
many $s$ and truncating the logarithms from below, then applying the
submean inequality and the increasing convex functional
$v\mapsto r^{-1}\log\int e^{rv}\dd\pi$ before passing to the limit.
By Lemma~\ref{rand}, for each real $b$,
\[
 |\{z\in Z:H_b(z)>\la^{\delta-d_0+\gamma/3}\}|\longrightarrow0 .
\]
Take $\alpha>0$ with $2\alpha(C_0+|\delta-d_0|+\gamma+1)<\gamma/2$.
Choose $\kappa$ so that the harmonic measure of the semicircle
at $i\kappa$ is less than $\alpha$. By bounded convergence on the
diameter and Chebyshev's inequality, outside a set of volume $o(1)$
in $Z$ the bad real parameters have harmonic measure at most $\alpha$.
Let $\omega_\kappa$ be harmonic measure at $i\kappa$ and let
$D_z$ be the union of the semicircle and the bad part of the
diameter. For the remaining $z$ we have $\omega_\kappa(D_z)\leq2\alpha$.
Writing $\alpha_0=\delta-d_0+\gamma/3$, we obtain
\begin{align*}
 \log H_{i\kappa}(z)
 &\leq \int\log H_b(z)\dd\omega_\kappa(b)\\
 &\leq\{\alpha_0+2\alpha(C_0+|\alpha_0|)\}\log\la+O(1)\\
 &\leq(\delta-d_0+\gamma)\log\la+O(1).
\end{align*}
Integration over this subset of $Z$ proves~\eqref{small}.
\end{proof}

The input scales are chosen to compare the bound in~\eqref{small}
with an $L^6$ estimate on the exit chart. Fix rational numbers $0<u<1/4$, $0<\eps<u/20$, $0<\nu<\eps/4$.
In the notation of Section~\ref{avg} choose $N$ large enough for \eqref{mass}.
Set
\begin{equation}\label{scales}
\begin{gathered}
 U=\la^u,\quad V=\la^{(1+2u)/3},\quad J=\la/U^2,\quad D=J\la/U,\\
 A=\la^{(2-2u)/3-\eps},\quad B=\la^{(1-4u)/3},\quad
 k=s\rho/V,\quad l=s\rho^2/(2\sqrt N V^2),\quad a_u=1/6-2u/3 .
\end{gathered}
\end{equation}
Thus $AB=J\la^{-\eps}$, $AV/\la=\la^{-\eps}$, $l\sim B$ and
$B/V=\la/V^3=\la^{-2u}$. Write $e(\theta)=(\sin\theta,\cos\theta)$,
$\Theta(w)=\frac12\arcsin(2w)$. Fix an integer $m_1>1+2/u$. Below we realize
an angle $\alpha(y)=\Theta(K(\rho y/U))$ with
\[
 \sin\alpha(y)=\rho y/U+O(U^{-m_1}),\quad
 \alpha'(y)\sim U^{-1},
\]
including derivatives of the remainder on the angular support.
Let $d\pi(c)=\omega(c)\,dc$ be a probability measure on $\mathbb R$
with smooth density supported in $|c-c_0|<c_0/32$, where $c_0=1/32$,
and positive near $c_0$. Set $\mathcal C=\supp\omega$ and choose $b_1\in C_c^\infty(-1,2)$ equal to one on $[0,1]$. In $O$,
in coordinates $(x,t)$ centered at zero, set
\begin{equation}\label{input}
\begin{aligned}
 \wh{v_c}(\lambda e(\alpha(y)))&=D^{-1/2} b_1((\lambda-\la)/J)b_0(y)
                  e^{i\lambda G_c(y)},\quad G_c(y)=-\rho cy/V,\\
 f_c&=(i\la)^{-m}\partial_t^m(\chi_O v_c),
\end{aligned}
\end{equation}
where $\chi_O$ is supported in $O$ and equals one near zero.
We extend the multiplier by zero. In the rescaled variables
$U\xi_1/\la,(\xi_2-\la)/J$ its support is bounded. The Jacobian
from $((\lambda-\la)/J,y)$ has modulus $U(\lambda/\la)\alpha'$,
and the phase $\lambda G_c+(cU/V)\xi_1$ has bounded derivatives of
all fixed orders. Fourier inversion and \eqref{localized} with
$L_1=\la/U,L_2=J$ yield
\[
 \nm{f_c}2M\lesssim1,\qquad
 \|f_c\|_{X^p(M,g_b)}\lesssim\la^{-(2-3u)h_p}.
\]

\begin{lem}\label{six}
For each fixed $\kappa\in(0,b_*)$, let $w_s=\calR_{i\kappa}(s)f_c$. Then
\[
 \nm{\sup_{s\in I}|w_s|}6Z\lesssim(\log\la)^C\la^{1/6}J^{-1/3}
 =(\log\la)^C\la^{-a_u}
\]
uniformly in $c$.
\end{lem}
\begin{proof}
Let $H=\nm{w_s}2M$. Taking imaginary parts gives
$\tau H^2\lesssim|\ip{f_c}{w_s}|$.
Take a flat cutoff $\chi=1$ near $\supp\chi_O$. The local energy
estimate on $\supp\nabla\chi$ gives $\nm{[L,\chi]w_s}2M\lesssim\la H$
by integration against a cutoff times $\ol w_s$. In this chart
\[
 \wh{\chi w_s}(\xi)=
 \frac{-i\zeta\wh{f_c}(\xi)/\pi+\wh{[L,\chi]w_s}(\xi)}
 {|\xi|^2-\zeta^2}.
\]
By \eqref{input}, $\int_{j\leq|\xi|<j+1}|\wh{f_c}|^2\dd\xi\lesssim J^{-1}$
with rapid decay away from the enlarged band. Apply Plancherel
and Cauchy--Schwarz to obtain
\[
 \tau H^2\lesssim(\log\la)^C(J^{-1}+J^{-1/2}H).
\]
Here we used $\frac{\la}{\bigl|\,|\xi|^2-\zeta^2\,\bigr|}\lesssim(\tau+\bigl|\,|\xi|-s\,\bigr|)^{-1}$.
Differentiating the equation and using the global inverse bound gives
$\nm{w_s}2M+\nm{\partial_s w_s}2M\lesssim(\log\la)^CJ^{-1/2}$.
For $v=\chi_Z\partial_s^j w_s$, $j=0,1$, with a flat cutoff equal
to one on $Z$, the same local estimate gives
\[
 \nm v2M+\la^{-1}\nm{(L-s^2)v}2M\lesssim(\log\la)^CJ^{-1/2}.
\]
The unit spectral cluster bound from $L^2$ to $L^6$ and
$\sum_{j\geq0}(1+j)^{1/3}(1+|j-s|)^{-2}\lesssim\la^{1/3}$
give $\nm v6M\lesssim(\log\la)^C\la^{1/6}J^{-1/2}$.
Apply Sobolev's inequality on each unit interval in $s$ and sum the
sixth powers over $O(J)$ intervals.
\end{proof}

By H\"older's inequality, the estimates in the preceding two lemmas
reduce the surface case to establishing the following lower bound.
\begin{prop}\label{surface}
For the parameters in~\eqref{scales}, one can choose a closed surface,
a function $a$ and open sets $O,Z$ as above so that, for each fixed
$\kappa\in(0,b_*)$ and all sufficiently large $\la$ in the chosen sequence,
\begin{equation}\label{lower}
 \inf_{|E|\leq|Z|/2}\int_{Z\setminus E}\int_{\mathcal C}
       \sup_{s\in I}|\calR_{i\kappa}(s)f_c(z)|\dd\pi(c)\,\vol(z)
       \gtrsim\la^{-a_u-\eps-\nu}.
\end{equation}
\end{prop}
The relevant affine function of $u$ is
\[
 d(u)=(2-3u)h_p-a_u
      =2h_p-\frac16+u\left(\frac23-3h_p\right).
\]
Consequently
\[
 \sup_{0<u<1/4}d(u)=\max\{d(0),d(1/4)\}
 =\max\left\{2h_p-\frac16,\frac54 h_p\right\}=\delta_2^*(p).
\]
Choose a rational $u\in(0,1/4)$ with $\Delta=d(u)-\delta>0$.
We take $u$ close to zero if $p<18/13$ and close to $1/4$ if $p>18/13$.
When $p=18/13$, we have $d(u)=5/18$ for every such $u$.
For each fixed $u$ the exponent $(1-4u)/3$ of $B$ is positive,
$J/\sqrt\la\to\infty$ and $AU/\la=\la^{-(1-u)/3-\eps}
\leq\la^{-1/4}$.
Fix $0<r<\min(p,1)$, $1=\theta/r+(1-\theta)/6$ and take
$\eps+\nu<\theta\Delta/2$. With $d_0=(2-3u)h_p$ and $\gamma=\Delta/2$,
apply Lemma~\ref{trans} with $\eta=|Z|/2$. For
$\mathcal Y=(Z\setminus E)\times\mathcal C$ and $F(z,c)=\sup_{s\in I}|w_s(z)|$,
Lemma~\ref{six} gives
\begin{align*}
 \nm F1{\mathcal Y}
 &\leq \nm Fr{\mathcal Y}^\theta\nm F6{\mathcal Y}^{1-\theta}\\
 &\lesssim(\log\la)^C\la^{\theta(\delta-d_0+\Delta/2)-(1-\theta)a_u}
 =(\log\la)^C\la^{-a_u-\theta\Delta/2}.
\end{align*}
The upper bound contradicts~\eqref{lower} along the sequence in the
proposition. For the construction of the surface, the parameters
$u,\eps,\nu$ are fixed in this order.

\medskip
The construction uses the rectangles of~\cite[Lemma 5.3]{zh}, with
the number of digits read in the first inverse strip varying from ray
to ray. In a flat strip, set
\[
 \theta(Y)=\Theta(\rho Y),\quad \sigma=x+t,\quad
 \Xi=z\cdot e(\theta(Y))+G(Y),\quad \beta=G'(Y)/\rho .
\]
On a section $\sigma=\mathrm{constant}$ the equation $\partial_Y\Xi=0$
gives
\begin{equation}\label{ray}
 x_*=\frac{\sigma\sin\theta-\beta\cos(2\theta)}{\cos\theta+\sin\theta}.
\end{equation}
Fix compact ranges for $Y$ and $\beta$. Given $d>0$, a translation
parameter $Y_0\in\mathbb R$ and a smooth function $H$, a rectangle
with Euclidean ends realizes the map below whenever $T_0$ is sufficiently large.
\begin{equation}\label{map}
 Y_+=dY+Y_0,\qquad \beta_+=(\beta+H'(Y))/d,\qquad
 G_+(Y_+)=G(Y)+T_0+\rho H(Y).
\end{equation}
For the density $(s\,\partial_y\theta(Y(y))/(2\pi))^{1/2}\dd y$,
the outgoing factor is $-i$. The computations of the maps below
omit the constant terms $T_0$.

The entrance angle in~\eqref{input} must be constructed to an
accuracy determined by $u$ through $(m_1-1)u>2$.
Write $w=\sin\theta\cos\theta$. A rotation through $\vartheta$ gives
\[
 w' =w\cos(2\vartheta)+\tfrac12\sin(2\vartheta)\sqrt{1-4w^2}.
\]
An affine map with $H=0$ then gives
\[
 D_a(w)=w+a(\sqrt{1-4w^2}-1),\qquad a=\tfrac12\tan(2\vartheta).
\]
To realize the inverse, we first apply the inverse affine map and
then rotate through the opposite angle. We have
\[
 D_a(w)=w-2aw^2+O(w^4),\qquad D_aD_{-a}(w)=w-8a^2w^3+O(w^4).
\]
If $F(w)-w$ and $G(w)-w$ start with $bw^r$ and $cw^s$, $r\ne s$,
the leading term of $FGF^{-1}G^{-1}(w)-w$ is $(r-s)bcw^{r+s-1}$,
as is seen by subtracting $G(F(w))$ from $F(G(w))$. Inversion changes the sign
of the leading coefficient, while iteration adds leading coefficients.
Starting with maps of orders two and three and taking successive
commutators with the quadratic map, we can prescribe any finite jet
tangent to the identity. We choose a composition $K$ such that
\[
 K(w)=w\sqrt{1-w^2}+O(w^{m_1}),\qquad
 \sin\Theta(K(w))=w+O(w^{m_1}).
\]
For the auxiliary rotations, first use a fixed small scale $\rho_a$
and $|\vartheta|\leq\rho_a/10$. In the variable $w/\rho_a$ all
translations are bounded and the slopes are close to one, so the
strict inequalities in the proof of \cite[Lemma 5.3]{zh} hold uniformly
for small $\rho_a$. After fixing the finite composition, decrease
$\rho$ to keep its intermediate images in these coordinate patches.
A change of angular scale preserves $\partial_y\theta$. Each rotation is realized by using both coordinate frames on the
same Euclidean region between the incoming and outgoing lines $\sigma=-1$ and $\sigma'=1$, restricted to a
neighborhood of the crossings.

Place $O$ at the center of a strip $S$. The map from $S$ to a strip
$D_+$ is $K^{-1}$, and the return map from $D_+$ to $S$ is multiplication
by $N$ followed by $K$. The successive angles in the $w$ coordinate are
$K(\rho N^j y/U)$ and $\rho N^j y/U$. The ray coordinate on the
auxiliary pieces is $O(U/V)$ by the chain rule applied to $G_c$.
On $D_+$ take $-1\leq\sigma\leq\rho^{-2}$. At its far end return
through $|\rho x|<\tfrac{2}{5N}$ while $|Y|\leq\tfrac{1}{4N}$, and leave through
$1/6<\rho x<1/3$ at $Y=y$. After $\log_N U$ dilations the state is
$(y,-c/V,G_c)$.

From this state, the maps in~\cite[Section 5.5]{zh} add the two
phases in~\eqref{sums}, with the length of the second digit string
depending on the ray.
For $d\geq0$ put $P_d=N^d$, with $\mathcal D_1=\{0\}$ and
$\check 0=0$ at depth zero. For $q\in\mathcal D_{P_d}$ and $\iota=\pm1$, set
\[
 F_{q,\iota}(Y,\beta)=(P_d Y-\iota q,(\beta+\check q)/P_d),\quad
 \calL_0(Y,\beta)=(Y/4,4\beta),\quad R_e(Y,\beta)=(Y,\beta+e).
\]
Read a digit $a'$ using $H(Y)=a'Y$, slope $N$ and translation
$-\iota a'$. For the inverse use $H(Y)=-a'(Y+\iota a')/N$,
slope $1/N$ and translation $\iota a'/N$. Both maps have positive traversal times.
Add $\Phi(y)/4$ to the ray coordinate by taking $H'=\Phi/4$.
For $|Ay-q_1|<\tfrac{1}{20}$, $q_1\in\mathcal D_A$, perform successively
$\mathcal T_j^{-1}R_{\epsilon_j}\mathcal T_j$, $j=0,1$, where
\[
 \mathcal T_j=F_{\check q,1-2j}^{-1}\calL_0(F_{q_1,-1}^{-1}F_{q_1,1})^j,
 \qquad \epsilon_j=(-1)^j/200.
\]
The rightmost map acts first. Direct substitution gives
\[
 \mathcal T_j(y,\beta)=(v_j,4P_d\beta-q),\qquad
 v_j=\frac{y/4+(1-2j)\check q-jq_1/(2A)}{P_d}.
\]
Since $R_{\epsilon_j}$ fixes $v_j$, the nonconstant phases of $\mathcal T_j,\mathcal T_j^{-1}$
cancel. The two increments of $\beta$ are $\epsilon_j/(4P_d)$. On subtracting
the initial $\Phi/4$ we obtain $(y,-c/V,G_c+\mathfrak d_{P_d}(q,q_1))$, where
\begin{equation}\label{length}
 \mathfrak d_{P_d}(q,q_1)=\rho(v_0-v_1)/200
 =\gamma_0\left(\frac{\check q}{P_d}+\frac{q_1}{4AP_d}\right).
\end{equation}
At $P_d=B$, \eqref{length} gives $\mathfrak d_B(q,q_1)=d_1(q_1)+d_2(q)$.

These operations can be realized on a fixed surface by choosing the
rectangle entered by a ray according to its crossing coordinates.
Use a separate strip for each occurrence of a full $F$ or $F^{-1}$
in these operations, with $-1\leq\sigma\leq\rho^{-2}$ or
$-\rho^{-2}\leq\sigma\leq1$, respectively. For each digit use one
rectangle repeatedly on that strip. By \eqref{ray},
$-x_*=\beta+O(\rho)$ at $\sigma=\pm1$ and
$\pm\rho x_*=Y+O(\rho)$ at $\sigma=\pm\rho^{-2}$.
We require both errors to be smaller than $\tfrac{1}{1000N}$.
The two ends of a digit rectangle are given by
\[
 \begingroup\renewcommand{\arraystretch}{1.3}
\begin{array}{c|cc}
 &\text{from the strip}&\text{back to the strip}\\ \hline
 F&|N\rho x-\iota a'|<\tfrac{2}{5}&|-Nx-a'|<\tfrac{2}{5}\\
 F^{-1}&|-Nx-a'|<\tfrac{2}{5}&|-N\rho x-\iota a'|<\tfrac{2}{5} .
\end{array}\endgroup
\]
They are disjoint for different digits and avoid the central openings
$|x|<\tfrac{1}{8}$ at the near end and $|\rho x|<\tfrac{1}{8}$ at the far end.
Join consecutive operations at central openings by \eqref{map},
inserting identity rectangles when necessary.

Only the first inverse strip has variable digit length. After $d$ digits, denote the prefix by $q$, with initial values
$P_0=1$ and $q=0$.
The state is
\begin{equation}\label{prefix}
 Y=(y/4+\check q)/P_d,\qquad
 \beta=P_d(\Phi(y)-4c/V)-q,\qquad b'=P_d\Phi(y)-q .
\end{equation}
Write $d_0'=\log_N B$, $d_{\max}=d_0'+\lfloor(\eps/4)\log_N\la\rfloor$,
$P_{\max}=P_{d_{\max}}=N^{d_{\max}}$. Uniformly for $d\leq d_{\max}$,
\[
 N|\beta-b'|\leq4N\sup|c|\,P_{\max}/V\lesssim_N\la^{-2u+\eps/4}<10^{-4}.
\]
In a fixed thin layer before $\sigma=1$, $N|x_*+\beta|<\tfrac{1}{500}$.
Choose $a\geq0$ there so that the integral along a crossing ray
vanishes for $|\beta|\leq\tfrac{17}{200}$ or $|N\beta-a'|\leq\tfrac{33}{100}$ for some digit,
and is bounded below by a positive constant for
$\tfrac{51}{500}\leq|\beta|\leq\tfrac{19}{50}$, $\min_{a'}|N\beta-a'|\geq\tfrac{37}{100}$.
Such an absorption term is obtained by replacing $\beta$ by $-x$
and taking inner widths $\tfrac{11}{125},\tfrac{67}{200}$
and outer widths $\tfrac{99}{1000},\tfrac{73}{200}$. Multiply by a bump in $\sigma$ and
a transverse cutoff equal to one on $|x|\leq\tfrac{2}{5}$. Products of flat
cutoffs of the form $\exp(-1/t)$ for $t>0$ can be chosen to satisfy
\begin{equation}\label{flat}
  |\partial^\alpha a|
  \lesssim_{\alpha,\eta}a^{1-\eta},
  \qquad |\alpha|\geq1,\quad 0<\eta<1.
\end{equation}

After crossing the layer, use smooth factors
\[
 \eta_0(b'),\qquad \eta_1(Nb'-a')\quad(a'\in\mathcal D_N)
\]
for termination and continuation, respectively. They take values
in $[0,1]$. Their inner and outer radii are $(\tfrac{41}{400},\tfrac{207}{2000})$ and
$(\tfrac{93}{250},\tfrac{189}{500})$, respectively. They have disjoint supports as functions
of $b'$ and are independent of $c$. Wherever their sum is less than
one, the absorption integral along the ray is bounded below by a positive constant.
For an unfinished prefix, $|Y|<\tfrac{13}{50}$ follows by iteration of
$Y\mapsto(Y+\iota a')/N$. The two opening tests are bounded by
$\tfrac{381}{1000}$ and $\tfrac{261}{1000}$, respectively. At depth $d_{\max}$ the ray is stopped before the layer.

For a completed path $|P_d(\Phi-4c/V)-q|<\tfrac{13}{125}$. On the return,
$\beta$ changes by $\tfrac{1}{200}$ in absolute value at the turn.
During the second reading of $q$ the perturbation in the digit test
at scale $P_{d'}$ with $0\leq d'<d$ is
$\tfrac{NP_{d'}}{200P_d}\leq\tfrac{1}{200}$. The remaining tails
are bounded by $\tfrac{N}{4(N-1)}+\tfrac{13}{125N}$ before the last digit.
The $q_1$ operations start with $|\beta|<\tfrac{7}{100}$ and end with
$|Ay-q_1|<\tfrac{1}{20}$, and $|(y-2q_1/A)/4|<\tfrac{7}{100}$.
Thus the same digits are read. More explicitly, on a completed
forward operation the initial $|\beta|$ and final $|Y|$ are less
than $\tfrac{3}{25}$. Iterating $\beta_+=(\beta+a')/N$ forward and
$Y=(Y_++\iota a')/N$ backward bounds both intermediate coordinates by $\tfrac{27}{100}$.

The ray leaves the digit strips at its original angle, having
acquired the additional phase $\mathfrak d_{P_d}(q,q_1)$. The angle
is then rescaled at the exit.
In the final strip $D_-$, the ray enters at $1/6<-\rho x<1/3$ and follows
successive applications of the map
$(Y,\beta)\mapsto(Y/N,N\beta)$ from $|x|<c_0/4$ to $|\rho x|<\tfrac{2}{5N}$.
Before the last visit $|\beta|\leq2c_0/N$. After $\log_N V$ steps
the state is $(y/V,-c,G_c+\mathfrak d_{P_d}(q,q_1))$. Extend the opening
$|x-c_0|<c_0/8$ to $t=3/2$, take $Z$ near $(c_0,5/4)$ with
$\inf_Z\omega(x)>0$, and insert a final absorbing layer beyond $Z$
satisfying \eqref{flat} and positive across every final ray.
It is disjoint from the earlier visits.

Glue each pair of openings once in the flat coordinates $(\sigma,x)$
with metric $(d\sigma-dx)^2+dx^2$. Delete the unpaired edges and
endpoints. The strict inequalities defining the openings leave fixed collars
around the crossings. Cut off away from these collars and truncate the strips
outside a fixed neighborhood of all rays. As in \cite[Section 5.9]{zh},
take a relatively compact smooth domain containing all supports,
make the metric a product near its boundary and double the domain.
All modifications are away from the supports.

Choose time $T_*$ for the ordinary rectangles and $K_*T_*$ for
each digit rectangle on the first inverse strip. Denote by $j_d$
the number of rectangles on a completed path of depth $d$. Neither
$j_d$ nor the constant length $T_d$ depends on the digits. With
$T=T_{d_0'}$ we have
\begin{equation}\label{times}
 T_d-T=(d-d_0')(K_*+3)T_*,\qquad
 T=d_0'K_*T_*+O(T_*\log_N\la).
\end{equation}
The error constant is independent of $K_*$. In total the four horizontal
operations require $4\log_N A$ digit steps. At the stopping
section the accumulated constant length is at least $d_{\max} K_*T_*$.
All nonconstant additions before stopping have absolute sum at most
$C_N(1+d_{\max})$, independently of $K_*$. Taking $K_*$ sufficiently large
leaves a gap of at least $c_*\log\la$ above $T$ even after subtracting
these terms and any fixed bounded exit phase.

\medskip
We prove Proposition~\ref{surface} by pairing the resolvent with
a family of functions supported in the exit chart. The two factors
of the test function correspond to the two summands of~\eqref{length}.
For $z=(x,t)\in Z$, put $\Phi_0=\Phi(0)$ and define
\begin{equation}\label{test}
 W_{s,c}(z)=e^{ist}\sqrt{\frac{k}{2\pi}}\int e^{ik(x-c)y'}\Psi_{1,s}(y')\dd y'
 \frac{l}{2\pi}\int e^{-ilt(v-\Phi_0)}\Psi_{2,s}(v)\dd v .
\end{equation}
Extend $W$ by zero off $Z$. By \eqref{sums} and Plancherel,
\begin{equation}\label{testbounds}
 \sup_{z,c}\int_I\mu_s|W_{s,c}(z)|\dd s
 \lesssim\frac{\sqrt{k}\,l\sqrt J}{AB}\lesssim\la^{a_u+\eps},
 \qquad \nm{W_{s,c}}2Z\lesssim\sqrt l .
\end{equation}
Outside integrals in $s$, the quantities $k,l$ in the estimates are
evaluated at $\la$. For measurable $F\subset Z$, let $j_*=j_{d_0'}$ and write
\[
 \mathfrak P_F(v)=i^{j_*}\iint\mu_s e^{-isT}
           \ip{v_{s,c}}{\one_F W_{s,c}}\dd s\dd\pi(c),\qquad
 \mathcal I(F)=\mathfrak P_F(\calR_{i\kappa}(s)f_c).
\]
All estimates below are uniform in $F$.

Averaging over $c$ permits restriction of the entrance angles to
the support of the first family of digits.
Take $0\leq\chi_0\leq1$ smooth, supported in $(-\tfrac{1}{20},\tfrac{1}{20})$ and
equal to one on $[-\tfrac{1}{125},\tfrac{1}{25}]$. Set $\chi_A(y)=\sum_{q_1\in\mathcal D_A}
\chi_0(Ay-q_1)$ and denote by $f_c^\dagger$ the input in \eqref{input}
with $b_0$ replaced by $b_0\chi_A$. Then
\begin{equation}\label{cut}
 \mathcal I(F)=\mathfrak P_F(\calR_{i\kappa}(s)f_c^\dagger)+\rap .
\end{equation}
On the support of the discarded part
$(1-\chi_A(y))\Psi_{1,s}(y')$ one has $|y-y'|\gtrsim A^{-1}$. For $|\lambda-s|\leq c_1\la/A$,
$c_1$ small, integration in $c$ before applying the inverse gives
\[
 \left|\wh\omega\left(\rho(\lambda y-sy')/V\right)\right|
 \lesssim_L(1+k/A)^{-L}\lesssim_L\la^{-L\eps}.
\]
The remaining norms and parameter volumes contribute at most a fixed
power of $\la$. Outside a smooth cutoff to this interval, divide
the untruncated Euclidean source by $|\xi|^2-\zeta^2$.
After extracting a fixed polynomial bound, each frequency derivative
of the amplitude, including $e^{i\lambda G_c}$, contributes at most
\[
 C\left(AU/\la+1/J+U/V+A/\la\right)\lesssim\la^{-1/4}.
\]
Thus the source and this particular solution are rapidly decreasing
outside any fixed neighborhood of zero, in every fixed Sobolev norm.
Cut the solution off inside $O$ and apply the global inverse to the
commutator and the truncation error. This gives \eqref{cut}.

Propagation through the rectangles in the preceding construction
requires the outgoing wave in the flat chart.
Set $\calL_\zeta=(L-\zeta^2(1+i\kappa a))/(2i\zeta)$, so that
\[
 \calL_\zeta\calR_{i\kappa}(s)f_c^\dagger=-f_c^\dagger/(2\pi),
 \qquad \|\calL_\zeta^{-1}\|_{L^2(M)\to L^2(M)}\lesssim\log\la .
\]
On a fixed collar above the source, the outgoing solution of the
flat equation with right-hand side $-f_c^\dagger/(2\pi)$ equals
\begin{equation}\label{outgoing}
 J^{-1/2}\int\sqrt{\frac{\zeta\alpha'(y)}{2\pi}}\,
 A_s^{\rm in}(y)\chi_A(y)e^{i\zeta(z\cdot e(\alpha(y))+G_c(y))}\dd y
   +O_{W^{1,2}_\la}(J^{-1/2}\la^{-1/4}),
\end{equation}
where $\|v\|_{W^{1,2}_\la}=\|v\|_2+\la^{-1}\|\nabla v\|_2$ on the collar and
\[
 A_s^{\rm in}(y)=\frac{\sqrt{Js\alpha'(y)}}{(2\pi)^{3/2}\sqrt D}
         (s\cos\alpha(y)/\la)^m b_0(y).
\]
For the proof, denote by $M_c$ the Fourier transform in \eqref{input}
with the additional factor $\chi_A$, prior to spatial truncation and
differentiation. The preceding derivative estimates give
$|\partial_\xi^\gamma M_c|\lesssim_\gamma D^{-1/2}\la^{-|\gamma|/4}$.
For $|b|\leq1$ let $K_b=(2\pi)^{-2}\wh{e^{bt}\chi_O}$. Since
$\int K_b=1$ and the Schwartz seminorms are uniformly bounded,
\[
 \wh{f_c^\dagger}(\xi,a'+ib)=
 \left(\frac{a'+ib}{\la}\right)^m
 \left[M_c(\xi,a')+O(D^{-1/2}\la^{-1/4})\right].
\]
This follows by convolution on the real plane. At distance $\gtrsim\la$
from the support the error is rapidly decreasing.

Let $w=(\zeta^2-\xi^2)^{1/2}$, $\operatorname{Im} w>0$. The kernel
$ie^{iw|t|}/(2w)$ gives the solution above the source
\[
 \frac1{2\pi}\int e^{ix\xi+itw}\frac{\zeta}{2\pi w}
                       \wh{f_c^\dagger}(\xi,w)\dd\xi .
\]
First truncate to $|\xi|\lesssim\la/U$ with fixed relative margins.
This preserves the support in $t$. The real Fourier tail and the
flat resolvent bound show that the discarded part is $\rap$.
Putting $\xi=s\sin\alpha$ yields
$w=s\cos\alpha+i\tau/\cos\alpha+O(\tau^2/s)$.
The negative root in the lower solution gives rapid decay. In the
upper solution the convolution error is bounded by
$O((\la/U)^{1/2}D^{-1/2}\la^{-1/4})$ by Plancherel.
Since $\dd\xi=s\cos\alpha\,\alpha'\dd y$, the real density is
$J^{-1/2}\sqrt{s\alpha'/(2\pi)}A_s^{\rm in}\chi_A$.

For $\phi=z\cdot e(\alpha)+G_c$ use
\[
 t/\cos\alpha-\phi=-\tan\alpha\,\partial_\alpha\phi
                  +\tan\alpha\,\partial_\alpha G_c-G_c .
\]
The last two terms are $O(1/V)$. In the difference of the damping
factors use the integral mean value formula and replace
$\tan\alpha\,\partial_\alpha\phi\,e^{is\phi}$ by
$(\tan\alpha/(is\alpha'))\partial_y e^{is\phi}$.
The resulting integration by parts yields an error of
$O((1+A)/\la)$, since $\tan\alpha/\alpha'$
has bounded derivatives. For coefficients depending on $x$, localize
and expand in an absolutely summable Fourier series in $x$ before
using Plancherel. The same estimates hold after application of $\la^{-1}\nabla$.
This proves \eqref{outgoing}. On side collars use real polar coordinates,
where $|\lambda\partial_y\phi|\gtrsim\la/U$ and the denominator is
radial. Each integration by parts gains $O(AU/\la)$.

For the continuation of~\eqref{outgoing} to the exit chart, the error
identity~\eqref{errors} separates the term $E_0$, estimated in $L^2(M)$,
from the other two terms, estimated after pairing with $W_{s,c}$.
Let $\theta_+(y)=\Theta(\rho y/V)$. The sum in~\eqref{model} runs over
completed paths with $0\leq d<d_{\max}$, $q\in\mathcal D_{P_d}$
and $q_1\in\mathcal D_A$.
\begin{lem}\label{global}
There is a smooth function $U_{s,c}$ on $M$ such that for $z\in Z$,
\begin{equation}\label{model}
\begin{aligned}
 U_{s,c}(z)
 &=\sum_{d,q,q_1}\frac{(-i)^{j_d}}{\sqrt J}
 \int\sqrt{\frac{\zeta\theta_+'(y)}{2\pi}}\,
 A_s^{\rm in}(y)\chi_0(Ay-q_1)C_{d,q}\\
 &\qquad\times
 e^{i\zeta(T_d+\mathfrak d_{P_d}(q,q_1)+G_c(y)+z\cdot e(\theta_+(y)))}\dd y .
\end{aligned}
\end{equation}
Here $C_{d,q}=C_{d,q}(s,c,y;\zeta)$ is the product of the digit cutoffs and the attenuations
on the critical rays. We omit the arguments below. The factor $C_{d,q}$ vanishes unless $|P_d\Phi(y)-q|<\tfrac{207}{2000}$ and
equals one for $P_d=B$, $|B\Phi(y)-q|\leq1/32$, $q\in\mathcal D_B$.
Moreover,
\begin{align}
 \calL_\zeta U_{s,c}+f_c^\dagger/(2\pi)
    &=E_0+E_1+E_2,\label{errors}\\
 \sup_{s,c}\nm{E_0}2M&\lesssim J^{-1/2}\la^{o(1)}
       (\la^{-1/4}+\sqrt{A/\la}+P_{\max}^2/\la),\label{reg}\\
 \sup_{F\subset Z}|\mathfrak P_F(\calL_\zeta^{-1}E_i)|&=\rap,
                   \qquad i=1,2.\label{special}
\end{align}
In \eqref{special}, the supremum is over measurable subsets of $Z$.
\end{lem}

\begin{proof}
We omit the common factor $J^{-1/2}$ for the moment. Write
$Y'=\partial_yY$ along each path. The wave on each visit to a strip is
\[
 (-i)^j\int\sqrt{\frac{\zeta\partial_y\theta(Y)}{2\pi}}\,
 A_s^{\rm in}\chi_A C_{\rm prev}\, e^{i\zeta(z\cdot e(\theta(Y))+G)}\dd y ,
\]
where $j$ counts the rectangles already traversed and $C_{\rm prev}$
is the product of the digit cutoffs and attenuation factors accumulated
along the preceding part of the ray. On the initial strip $C_{\rm prev}=1$.
In each rectangle the plane wave and its density are replaced by $\sqrt{\zeta Y'/(2\pi)}E_\zeta(z,Y)$,
retaining $e^{i\zeta G}$, where $E_\zeta$ is given by
\cite[(5.26)--(5.28)]{zh}. At every joint use
\begin{equation}\label{glue}
 \calL_\zeta(\vartheta v+(1-\vartheta)w)
 =\vartheta\calL_\zeta v+(1-\vartheta)\calL_\zeta w+
 [\calL_\zeta,\vartheta](v-w).
\end{equation}
The inhomogeneous solution is used only on the first visit to $O$,
and the localized functions for all visits are summed before the global
inverse is applied. The estimates for $E_0$ begin with the contributions
from the interiors and end collars of the rectangles.
Let $\varphi_{\rm rec}$ denote the phase in the oscillatory integral
for $E_\zeta$. In the turning coordinates of \cite[(5.28)]{zh},
\[
 \varphi_{\rm rec}(z,Y,\xi)
 =S_0(z,Y)+\xi v(z,Y)-\frac{\xi^3}{3},
\]
where $S_0$ is the part of the phase independent of $\xi$,
$v$ is the turning coordinate and $\xi$ is the integration variable.
Both the transport identity and the integration by parts in $\xi$
remain valid when we replace $s$ by $\zeta$.
For the interior $L^2$ bound, expand the factor
$e^{-\tau(S_0+\xi v-\xi^3/3)}$ in a Fourier series in $v$ on a
fixed compact set, and apply Plancherel to each term.
At the ends, the stationary phase expansion with parameter $s$
evaluates this factor at the stationary point. The factor $\sqrt{\zeta/s}=1+O(s^{-1})$
is absorbed in the remainder. Thus for each $Y$ the interior error
is $O_{L^2}(\la^{-1})$ and the end remainder is $O_{W^{1,2}}(1)$.
The matching of the two densities follows from \eqref{map}
and \cite[(5.27)]{zh}.
Since $\|[\calL_\zeta,\vartheta]v\|_2\lesssim\la^{-1}\|v\|_{W^{1,2}}$,
the end remainder contributes an error of $O(\la^{-1})$.

Along the paths $V^{-1}\lesssim Y'\lesssim A$.
At a given depth the active prefixes have disjoint $y$ supports.
Group the completed paths by termination depth and visit number.
The supports within each group, further separated according to $q_1$,
are again disjoint. Hence the total error is at most
\[
 C(1+\log\la)^2\la^{-1}\sqrt{\la A}.
\]
On unused collars and on branches not followed by the ray, the phase gradient in
$(\xi,Y)$ is bounded away from zero by \cite[Lemma 5.3]{zh} and the margins
in the preceding construction, since
\[
 \nabla_{(\xi,Y)}(\varphi_{\rm rec}+G)
 =\big(\partial_\xi\varphi_{\rm rec},
       \partial_Y\varphi_{\rm rec}+\rho\beta\big).
\]
In the strips use \eqref{ray}. The digit maps give
$|\partial_y^j\beta|\lesssim_j A^j$ for $j\geq1$.
The bounds below show that each integration by parts gains a
factor of $(AV/\la)\la^{o(1)}=\la^{-\eps+o(1)}$. Repeated integration
by parts therefore suffices for any fixed polynomial number of terms.

The amplitude changes across each absorbing layer according to
the absorption integral along the ray.
Extend the current layer by zero in its flat chart. Put
\[
 D_0(z,\theta)=\tfrac12\int_0^{C}a(z-re(\theta))\dd r,\qquad
 M_\zeta=e^{-\kappa\zeta D_0},
\]
with $C$ large enough to reach a point before the layer.
Since $e(\theta)\cdot\nabla D_0=a/2$,
\[
 \calL_\zeta(M_\zeta e^{i\zeta\Xi})
       =-(2i\zeta)^{-1}\Delta M_\zeta\,e^{i\zeta\Xi}.
\]
By \eqref{flat} and H\"older's inequality, $|\partial_{z,\theta}^\alpha D_0|\lesssim_{\alpha,\eta}D_0^{1-\eta}$
for all positive orders in $z,\theta$. Terms with $r$ differentiated
factors are bounded by
$C\la^rD_0^{r(1-\eta)}e^{-\kappa s D_0}\lesssim\la^{r\eta}$.
Thus every derivative of fixed order is bounded by $\la^{o(1)}$,
and all these derivatives decay rapidly if $D_0$ is bounded below.
The preceding absolute summation also bounds the interior error. Cut off after the final layer.

After passage through the absorbing layer in the first inverse
strip, $M_\zeta$ is constant along each ray.
Let $m_{P_d}$ be its value at the critical point on a section
$\sigma=x+t$. By \eqref{prefix} and \eqref{ray},
\[
 |\partial_y^r\partial_c^j\partial_s^h m_{P_d}|
 \lesssim_{r,j,h}\la^{o(1)}P_d^r(P_d/V)^j\la^{-h}.
\]
Since the preceding factors have modulus at most one, differentiating
their product introduces only powers of $\log\la$. First replace $M_\zeta$
by $m_{P_d}$ across one common section, then apply the digit cutoffs.
The choice of the absorbing layer makes the unassigned part rapidly
decreasing.
If $P_d=B$ and $|B\Phi-q|\leq1/32$, the intermediate digit tails are
at most $\tfrac{N}{4(N-1)}+1/(32N)$ and $B/V=o(1)$.
Every cutoff is one and the integrals of $a$ vanish. This proves
the assertions concerning $C_{d,q}$.

The error in replacing $M_\zeta$ by $m_{P_d}$ can be expressed
on the common section using
\[
 \partial_Y\Xi=\theta'(Y)(\cos\theta+\sin\theta)(x-x_*),\qquad
 M_\zeta-m_{P_d}=\partial_Y\Xi\,D_1.
\]
In the coordinates $(\sigma,x)$ the quotient has the representation
\[
 D_1=\frac{\int_0^1\partial_x M_\zeta(\sigma,x_*+v(x-x_*),\theta(Y))\dd v}
 {\theta'(Y)(\cos\theta+\sin\theta)} ,
\]
where $\partial_x$ is taken at fixed $\sigma$. Since $Y'=1/(4P_d)$
and $\partial_Y\beta=4P_d^2\Phi'(y)$, we obtain
\[
 |\partial_z^\alpha D_1|\lesssim_\alpha\la^{o(1)},\qquad
 |\partial_z^\alpha\partial_Y D_1|\lesssim_\alpha P_d^2\la^{o(1)}.
\]
Let
$\mathfrak a=(Y')^{-1/2}(-i)^j\sqrt{\theta'(Y)/(2\pi)}A_s^{\rm in} C_{\rm prev}D_1$.
Integration by parts gives the exact difference
\begin{equation}\label{split}
 -\frac{\sqrt\zeta}{i\zeta}\int e^{i\zeta\Xi}
       \big(\chi_A\partial_Y\mathfrak a+4P_d\chi_A'\mathfrak a\big)\dd Y .
\end{equation}
For the first term, expand the $x$-dependent coefficient, including
$e^{-\tau\Xi}$, in a Fourier series on a fixed compact interval.
Before multiplication by the prefactor, the coefficient of mode $j'$ is bounded by
\[
 C(1+|j'|)^{-2}\la^{o(1)}P_d^2(Y')^{-1/2}.
\]
The bound also holds for a normalized spatial derivative of the wave.
At fixed depth the images $Y=(y/4+\check q)/P_d$ are disjoint for
different prefixes. Since
\[
 |\partial_Y(s(\sin\theta-\cos\theta))|\sim\la,\qquad
 \sum_q\int_{\rm active}(Y')^{-1}\dd Y=\sum_q\int_{\rm active}\dd y\lesssim1 ,
\]
Plancherel on their union gives a further factor $\la^{-1/2}$.
Summation over the modes and integration in $\sigma$ yield the bound
$\la^{-1+o(1)}P_d^2$ in $W^{1,2}_\la$. The estimate~\eqref{reg} follows
by summing over the depths, applying \eqref{glue} and \eqref{outgoing},
and restoring the factor $J^{-1/2}$.

For the second term in~\eqref{split}, the angular support is
separated from that of the test function, permitting integration
by parts in $c$.
Let $E_1$ be the commutator in \eqref{glue} applied to the second term
of \eqref{split}. Since all angular transformations are independent of $c$,
the phase on each branch has the form
\[
 \Xi(z,y,c)=\Xi_0(z,y)-\rho cy/V,
\]
where $\Xi_0$ is independent of $c$. Consequently
\begin{gather*}
 E_1=\sum_\alpha\int e^{-ikcy}\chi_A'(y)R_\alpha(s,c,y)\dd y,\\
 \sum_\alpha\int|\chi'_A(y)|\sup_c\nm{\partial_c^jR_\alpha}2M\dd y
 \lesssim_j\la^{o(1)}\frac{A\sqrt{P_{\max}}}{\sqrt{J\la}} .
\end{gather*}
Here $\alpha$ ranges over the prefixes and
$R_\alpha(s,c,y)\in L^2(M)$ is the amplitude remaining after
factoring out $e^{-ikcy}\chi_A'(y)$. The change of variables back
to $y$ gives $4P_d\sqrt{Y'}/\sqrt{J|\zeta|}=2\sqrt{P_d/(J|\zeta|)}$.
The spatial derivative in the commutator is compensated by $1/\zeta$.
The remaining $c$ dependence is through $e^{\tau\rho cy/V}$, the
critical point in $D_1$ and the earlier scalar factors. Each derivative
of a critical coordinate costs $O(P_d/V)$, with $P_{\max}/V=o(1)$.
The cutoffs are independent of $c$, so at most one prefix occurs
per depth even after taking $\sup_c$. The bound follows using
$\|\chi'_A\|_1\lesssim A$ and $\sum_{d<d_{\max}}N^{d/2}\lesssim\sqrt{P_{\max}}$.

By \eqref{test} we may write
\[
 \ol{W_{s,c}(z)}=\int e^{ikcy'}T_s(z,y')\dd y',
 \qquad
 \int\nm{T_s(\cdot,y')}2Z\dd y'\lesssim\sqrt k\,l,
\]
where $T_s$ is independent of $c$.
On the joint support $|y-y'|\gtrsim A^{-1}$. Since the resolvent is
independent of $c$, we can integrate in $c$ before applying it.
With $R=R_\alpha(s,c,y)$, integration by parts in $L^2(M)$ gives
\[
 \int e^{ikc(y'-y)}R\omega(c)\dd c
 =\frac{(-1)^j}{(ik(y'-y))^j}
   \int e^{ikc(y'-y)}\partial_c^j(R\omega(c))\dd c .
\]
Since multiplication by $\one_F$ has norm at most one,
\begin{align*}
 |\mathfrak P_F(\calL_\zeta^{-1}E_1)|
 &\lesssim_j\la^{o(1)}\sqrt k\,l\, A\sqrt{P_{\max}/\la}(A/k)^j\\
 &\lesssim_j\la^{1-3u-7\eps/8-j\eps+o(1)} .
\end{align*}
This proves \eqref{special} for $i=1$.

For the paths reaching depth $d_{\max}$ we use the time separation in
\eqref{times} and shift the spectral parameter into the upper half-plane.
Let $E_2$ be the commutator of a fixed descending cutoff with the
incoming model waves at depth $d_{\max}$, before the next layer. All
nonstationary errors were included in $E_0$. Continue the explicit
model to $w=s+iv$, $0\leq v\leq H$, $\zeta_w=w+i\tau$, using the
positive branch on the real axis for powers of $w$ and the holomorphic
test factor $\ol{W_{\ol w,c}}$. On $\supp\mu_s$ the radial cutoff equals one, so $A_s^{\rm in}$ extends
by its explicit formula following~\eqref{outgoing}. For fixed $H$ and large $\la$,
\[
 \operatorname{Im}(\zeta_w^2(1+i\kappa a))=2s(v+\tau)+\kappa a(s^2-(v+\tau)^2)
 \geq2s\tau.
\]
The inverse thus extends holomorphically with norm $O(\log\la)$.
Denote the pairing integrand after the $c$ integration, without
$\mu_s$, by $G_F(w)$. Let $S_{\rm stop}$ be the least stopping phase and let $C_W$
bound the absolute values of the test phases divided by $s$. Then
\[
 |G_F(s+iv)|\lesssim_H\la^{C_1}e^{-v(S_{\rm stop}-T-C_W)}
       \lesssim_H\la^{C_1-vc_*}.
\]
Here $S_{\rm stop}$ is measured as a length, and the last inequality
follows from \eqref{times}. The exponent $C_1$ is independent of $H$ since
the number of paths is polynomial, their attenuations have modulus
at most one and all length contributions are included in $S_{\rm stop}$.
For $w=s+iv$ and an integer $b\geq1$, put
\[
 \bar\partial_w=\frac12(\partial_s+i\partial_v),\qquad
 \widetilde\mu(w)=\sum_{j=0}^b\frac{(iv)^j}{j!}\partial_s^j\mu_s .
\]
Then $\widetilde\mu$ vanishes on the vertical edges and
$|\bar\partial_w\widetilde\mu|\lesssim_{b,H}J^{-b-3/2}$.
The Cauchy--Green formula gives
\[
 |\mathfrak P_F(\calL_\zeta^{-1}E_2)|
 \lesssim_{b,H}\la^{C_1-Hc_*}J^{1/2}+\la^{C_1}J^{-b-1/2}.
\]
Take $H$ and then $b$ sufficiently large. This proves \eqref{special}
and completes the construction.
\end{proof}

\begin{proof}[Proof of Proposition~\ref{surface}]
For the integral $\mathcal I(F)$, take an arbitrary measurable set
$F\subset Z$. By \eqref{testbounds}, \eqref{cut} and \eqref{errors}--\eqref{special} of Lemma~\ref{global},
we have
\begin{align*}
 |\mathcal I(F)-\mathfrak P_F(U)|
 &\lesssim\la^{o(1)}\sqrt B(\la^{-1/4}+\sqrt{A/\la}+P_{\max}^2/\la)\\
 &\lesssim\la^{o(1)}
 (\la^{-1/12-2u/3}+\la^{-u-\eps/2}+\la^{-1/6-10u/3+\eps/2})
 =o(\la^{-\nu}).
\end{align*}
Insert \eqref{test} and \eqref{model}. Denote the two test digits
by $q_1',q'$ and the angles by $y',v$. Apart from the damping, the
phase divided by $s$ is
\begin{align*}
 &T_d-T+\mathfrak d_{P_d}(q,q_1)-d_1(q_1')-d_2(q')
   +x\sin\theta_+(y)+t(\cos\theta_+(y)-1)\\
 &\hspace{22mm}
   -\frac{\rho}{V}\{cy+(x-c)y'\}
   +\frac{\rho^2t}{2\sqrt N V^2}(v-\Phi_0).
\end{align*}
If $d\ne d_0'$, then \eqref{times} gives a lower bound of $T_*/2$
for the absolute value of this expression, after increasing $T_*$ if
necessary. Each integration by parts in $s$ gains a factor of
$J^{-1}\la^{o(1)}$. For $d=d_0'$, integrate
in $c$ to restrict to $|y-y'|\lesssim\la^{\eps/3}/k_{\min}$,
where $k_{\min}=\la\rho/V$. The discarded part is $\rap$ and
$A\la^{\eps/3}/k_{\min}=o(1)$ forces $q_1=q_1'$.
If $q\ne q'$, then
\[
 |d_2(q)-d_2(q')|\geq\gamma_0/B,\qquad
 \la^{-1+\eps/3}+V^{-2}=o(B^{-1}).
\]
Up to a constant, the second expression bounds the remaining
terms of the phase.
A cutoff independent of $s$ may be used here. Each integration by
parts in $s$ gains $(B/J)\la^{o(1)}$. Hence only the diagonal remains.

Fix $z$, $q$ and $q_1$. Suppressing these parameters, let
$A_1(y)=p_{1,q_1}\psi(Ay-q_1)$ and put
\[
 D_s(y,c)=\chi_0(Ay-q_1)A_s^{\rm in}(y)C_{d_0',q}
 e^{-\tau(T+d_1(q_1)+d_2(q)+G_c(y)+z\cdot e(\theta_+(y)))}.
\]
The full $y'$ interval for this digit can be restored using the
same estimate in $c$. Fourier inversion gives
\begin{align*}
 \frac{k}{2\pi}\iint e^{ik(x-c)(y-y')}\omega(c)D_s(y,c)A_1(y')\dd c\dd y'
 =\omega(x)D_s(y,x)A_1(y)+O(\la^{-\eps+o(1)}).
\end{align*}
Set $r=k(y-y')$. The error from replacing $A_1(y-r/k)$ by $A_1(y)$
is estimated using the $c$ derivatives, giving
\[
 C\frac Ak\int |r|\,|\wh{\omega D_s}(r)|\dd r
 \lesssim \la^{-\eps+o(1)}.
\]
Here the Fourier transform is taken with respect to $c$.
The $y$ supports are disjoint for
different $q_1$ and for different $q$ at this depth.

Since $s\sin\theta_+=ky+O(s/V^3)$,
$s\cos\theta_+=s-l(\Phi(y)-\Phi_0)+O(s/V^4)$ and
$\sqrt{\zeta\theta_+'(y)/k}=1+O(V^{-2}+\tau/s)$,
the remaining errors are $O(\la^{-2u+o(1)})$.
For the sum $D_*$ of the nonnegative absorption integrals,
$|e^{-\kappa\zeta D_*}-e^{-\kappa sD_*}|\lesssim\tau/s$.
The remaining longitudinal factor is
\[
 \frac{l}{2\pi B}p_{2,q}\int\psi(w)
          e^{i(lt/B)(w-(B\Phi(y)-q))}\dd w.
\]
Its real part is at least $c p_{2,q}$ since $|B\Phi(y)-q|<\tfrac{207}{2000}$
and $l/B\leq\rho^2/\sqrt N$. The factors common to all terms also satisfy
$i^{j_*}(-i)^{j_*}=1$ and $e^{-\tau T}\gtrsim1$.
On the support of $a_2(\Phi(y))$ the corresponding attenuation is
one by Lemma~\ref{global}. By \eqref{mass} and $\int\mu_s\dd s=\sqrt J$,
\[
 \operatorname{Re} \mathcal I(F)\geq c|F|\int b_0(y)a_1(y)a_2(\Phi(y))\dd y-o(\la^{-\nu})
 \geq c'|F|\la^{-\nu}-o(\la^{-\nu}).
\]
Taking $F=Z\setminus E$, $|E|\leq|Z|/2$, and using \eqref{testbounds}
proves \eqref{lower}.
\end{proof}

Together with the case $n\geq3$, this contradicts~\eqref{assume}
for every $n\geq2$, $0<p<2$ and $0\leq\delta<\mx$. Since only
finitely many spectral terms occur on a bounded interval of radii,
$\{x:\BM f(x)=\infty\}=D_g(f,\delta)$. At least one of the real and imaginary parts of the resulting $f$
therefore has unbounded means on a set of positive volume. This proves
Theorem~\ref{ae}(i).

For $0<p\leq1$, the weak-type estimate in Theorem~\ref{max}(ii)
would imply~\eqref{assume}. Hence $\delta\geq\mx$, which proves
(ii)$\Rightarrow$(iii) and completes the proof of Theorem~\ref{max}.

\section{Proof of Theorem~\ref{ae}(ii)}\label{zero}
The proof of Theorem~\ref{ae}(ii) uses Zhang's approximate
eigenfunctions~\cite[Lemma~6.2]{zh}, with coefficients weighted so
that the full sum remains uniformly bounded while a one-sided partial
sum grows logarithmically.

We use coordinates of period one throughout this section. Write
$\mathbb T=\R/\Z$, $z=(x,\theta)$ and $g_b=e^b(dx^2+d\theta^2)$.
Set $S_R^b=B_R^0(g_b)$ and $\pi_1(z)=x$. Measures and norms refer to the flat metric unless otherwise
specified. For an open interval $I\subset\mathbb T$
put $S_I=I\times\mathbb T$.

\begin{lem}\label{strip}
Let $s\geq2$ be an integer and $0<\eps<1/4$. For arbitrarily large
$a$, there exist finitely many radii $R_\ell\in(a,2a)$, a number
$r>0$ and real-valued functions $h,u\in C_c^\infty(S_I)$ satisfying
\[
 \|h\|_{C^s}<\eps,\quad |\pi_1(\supp\nabla h)|<\eps|I|,
 \qquad \|u\|_\infty\leq\eps .
\]
For each smooth real-valued function $b$ with $\|b-h\|_{C^0(S_I)}<r$, put
\[
 G_I(b)=\{z\in S_I:\max_\ell|(S_{R_\ell}^b-S_a^b)u(z)|>1\}.
\]
Then for every interval $J\subset\mathbb T$ of length $|I|$,
\begin{equation}\label{fraction}
 |G_I(b)\cap(I\times J)|\geq c_*|I|^2
\end{equation}
with an absolute constant $c_*>0$.
\end{lem}
\begin{proof}
Let $\mathcal P_N(t)=\prod_{\ell=1}^N(t-\ell)$, and let $\mu_j\in(j,j+1)$, $1\leq j<N$, be
the zeros of $\mathcal P_N'$. Choose $0\leq\eta_0\leq1$ smooth, supported
in $(1/8,7/8)$ and equal to one on $[1/4,3/4]$. Set
\[
 c_{\ell j}=(\ell-\mu_j)^{-1},\quad b_j=\eta_0(\mu_j/N),\quad
 A_\ell=\sum_{j=1}^{N-1}b_jc_{\ell j},\quad L_\ell=\sum_{j<\ell}b_jc_{\ell j}.
\]
Writing $H_m=\sum_{r=1}^m1/r$, $H_0=0$, we have
$\sum_j c_{\ell j}=\mathcal P_N''(\ell)/\mathcal P_N'(\ell)=2(H_{\ell-1}-H_{N-\ell})$. Hence
\[
 A_\ell=2\eta_0(\ell/N)(H_{\ell-1}-H_{N-\ell})
       +\sum_{j=1}^{N-1}\frac{\eta_0(\mu_j/N)-\eta_0(\ell/N)}{\ell-\mu_j}.
\]
The first term is bounded on the support of the cutoff, while
each summand is at most $\|\eta_0'\|_\infty/N$ in modulus. For
$N/2\le \ell\le 2N/3$, taking $j=\ell-m$, $1\le m\le N/8$,
gives $b_j=1$ and $0<\ell-\mu_j<m$. Thus
\[
 \max_\ell|A_\ell|\lesssim1,\qquad
 \min_{N/2\leq \ell\leq2N/3} L_\ell\geq H_{\lfloor N/8\rfloor}.
\]

Divide the middle quarter of $I$ into $N$ intervals of length
$4w=|I|/(4N)$ with centers $x_\ell$. Put $J_\ell=\{x\in I:|x-x_\ell|<3w/2\}$
and $\varphi_\la(\theta)=\sqrt2\cos(2\pi\la\theta)$. With $N$ fixed, let the integer $\la$ tend to infinity and put
$\tau=\la^{-s-3}$.
By~\cite[Lemma 6.2]{zh} there are $E\sim\la^2$, real
$h,V_j\in C_c^\infty(S_I)$ and real $L^2(J_\ell)$-normalized $p_\ell$
extended by zero such that
\begin{align*}
 &\|h\|_{C^s}=o(1),\qquad |\pi_1(\supp\nabla h)|<\eps|I|,\\
 &Z_j=\varphi_\la\sum_\ell c_{\ell j}p_\ell,\qquad \|V_j-Z_j\|_2=o(1),\\
 &\|(-\Delta-Ee^h-\tau\mu_j)V_j\|_2=o(\tau).
\end{align*}
Take $a=\sqrt E$, $R_\ell=\sqrt{E+\ell\tau}$, $r=\tau^2$ and
$Q_\ell^b=S_{R_\ell}^b-S_a^b$ for $1\leq\ell\leq N$.
For $\|b-h\|_{C^0(S_I)}<r$, $L_b=-\Delta_{g_b}=-e^{-b}\Delta$
and $\xi_j=E+\tau\mu_j$ give
\begin{align*}
 \|(L_b-\xi_j)V_j\|_{L^2(g_b)}
 &\le o(\tau)+O_N(E\tau^2+\tau\|1-e^b\|_{L^\infty(S_I)})=o(\tau),\\
 \|(Q_\ell^b-\one_{\{j<\ell\}})V_j\|_{L^2(g_b)}
 &\le\frac{\|(L_b-\xi_j)V_j\|_{L^2(g_b)}}{\tau\dist(\mu_j,\Z)}=o(1).
\end{align*}
The second inequality follows from the spectral theorem since
$Q_\ell^b=\one_{[E,E+\ell\tau)}(L_b)$.

By~\cite[(6.7)]{zh}, on $J_\ell$ we have
$p_\ell=C_\ell\exp(-\la^{1/4}\psi(|x-x_\ell|))$, where $\psi$ is
nonnegative, vanishes on $[0,w]$ and is bounded below by a
positive constant on $[5w/4,3w/2]$. Hence
$(3w)^{-1/2}\le C_\ell\le(2w)^{-1/2}$.
Multiply $p_\ell$ by a smooth cutoff in $J_\ell$ equal to one on
$|x-x_\ell|\le5w/4$ and taking values in $[0,1]$. Denote the resulting
functions by $\widetilde p_\ell$ and the corresponding sums by
$\widetilde Z_j$. Since $\|\widetilde p_\ell-p_\ell\|_2=o(1)$, the contraction property
of $Q_\ell^b$ on $L^2(g_b)$ and the relation $e^b=1+o(1)$ on $S_I$ give
\[
 \|Q_\ell^b\widetilde Z_j-\one_{\{j<\ell\}}\widetilde Z_j\|_{L^2(S_I)}
 =o(1)
\]
uniformly in the allowed $b$.

Choose a small absolute constant $c_0>0$ and set
\[
 u=c_0\eps\sqrt w\sum_j b_j\widetilde Z_j
   =c_0\eps\sqrt w\,\varphi_\la\sum_\ell A_\ell\widetilde p_\ell .
\]
Disjointness of the $J_\ell$ gives $\|u\|_\infty\le\eps$. On
$|x-x_\ell|\le w/2$,
\[
 Q_\ell^b u=c_0\eps\sqrt w\,\varphi_\la C_\ell L_\ell+\mathcal E_\ell,
 \qquad \mathcal E_\ell=Q_\ell^b u-c_0\eps\sqrt w\sum_{j<\ell}b_j\widetilde Z_j,
 \qquad\|\mathcal E_\ell\|_{L^2(S_I)}=o(1).
\]
For $N/2\le \ell\le 2N/3$ and $|\varphi_\la|\ge1/2$ the main term has
modulus at least $c\eps\log N$. Choose $N$ large enough that this
exceeds $3$. The cores of the corresponding intervals have total
length $\gtrsim|I|$.
If $\la|I|\ge4$, complete periods cover at least half of every $J$
of length $|I|$. The main term therefore exceeds $3$ in modulus on
a set of measure at least $2c_*|I|^2$ in $I\times J$. Taking
$\la$ large enough that $\sum_\ell\|\mathcal E_\ell\|_{L^2(S_I)}^2<c_*|I|^2$
proves~\eqref{fraction}.
\end{proof}

\begin{proof}[Proof of Theorem~\ref{ae}(ii)]
Fix a neighborhood of the flat metric and $0<\eta<1$. Choose
$s_0\ge2$ and $\eps_0\in(0,1/4)$ such that $\|b\|_{C^{s_0}}<\eps_0$
ensures that $g_b$ belongs to the neighborhood and that
$e^{2\eps_0}\eps_0<\eta$.
Set $r_0=\eps_0$. At step $k\ge1$ take
\[
 s_k=s_0+k,\quad 0<\eps_k<\tfrac14\min(\eps_{k-1},r_{k-1}),\qquad
 O_k=\mathbb T\setminus\bigcup_{\ell<k}\pi_1(\supp\nabla h_\ell).
\]
Choose a finite family $\mathcal I_k$ of disjoint open intervals
with closures in $O_k$, lengths at most $2^{-k}$ and
$|O_k\setminus\bigcup_{I\in\mathcal I_k}I|<2^{-k}$.
On each $S_I$ the partial sum $\sum_{\ell<k}h_\ell$ equals a constant
$d_{k,I}$. Apply Lemma~\ref{strip} with $s_k,\eps_k$ to obtain
$h_{k,I},u_{k,I},r_{k,I}$ and radii with $e^{-d_{k,I}/2}a>k$.
Put
\[
 h_k=\sum_{I\in\mathcal I_k}h_{k,I},\qquad
 r_k=\min_{I\in\mathcal I_k}r_{k,I},\qquad b=\sum_{k\ge1}h_k.
\]
Disjointness gives $\|h_k\|_{C^{s_k}}\le\eps_k$ and
$|\pi_1(\supp\nabla h_k)|\le\eps_k$. Thus $b$ is smooth,
$\|b\|_{C^{s_0}}<\eps_0$ and
\[
 \|b-d_{k,I}-h_{k,I}\|_{C^0(S_I)}
 \le\sum_{\ell>k}\eps_\ell<r_{k,I}.
\]
Since $S_R^{b-d}=S_{e^{-d/2}R}^b$, the sets
$G_{k,I}=G_I(b-d_{k,I})$ satisfy~\eqref{fraction} for the final
metric with rescaled radii greater than $k$.

Let $G_k=\bigcup_I G_{k,I}$ and $K=(\bigcap_k O_k)\times\mathbb T$.
Then
\[
 \frac{|\,\mathbb T^2\setminus K\,|_{g_b}}{|\mathbb T^2|_{g_b}}
 \le e^{2\eps_0}\sum_k\eps_k<\eta,\qquad
 |K\setminus\limsup_k G_k|=0 .
\]
For almost every $(x,\theta)\in K$, the Borel--Cantelli lemma gives
$x\in I_k\in\mathcal I_k$ for all sufficiently large $k$.
If $K\setminus\bigcup_{k\ge m}G_k$ had positive measure for some
$m$, it would have a density point with this property. The squares
$I_k\times J_k$, with $J_k$ centered at $\theta$ and $|J_k|=|I_k|$,
lie in neighborhoods centered at the density point with side length
$2|I_k|$. By~\eqref{fraction} a fixed proportion of each such
neighborhood lies in $G_k$, a contradiction.

Let $\sigma_{k,I}$ be independent symmetric signs. The series
\[
 F_\omega=\sum_{k\ge1}k\sum_{I\in\mathcal I_k}\sigma_{k,I}(\omega)u_{k,I}
\]
converges uniformly since $\sum_k k\eps_k<\infty$. Fix
$z\in\limsup_k G_k$. For infinitely many $k$ there are $I$ and
$Q=S_{R'}^b-S_{a'}^b$ with $R',a'>k$ and $|Qu_{k,I}(z)|>1$.
Conditioning on all the remaining signs gives
\[
 QF_\omega(z)=A+\sigma_{k,I}B,\qquad |B|=k|Qu_{k,I}(z)|>k .
\]
It follows that $\Pr\{\sup_{R>k}|S_R^b F_\omega(z)|>k/2\}\ge1/2$
along this subsequence. These events decrease in $k$, so their
intersection has probability at least $1/2$. Changing finitely many
signs adds a smooth function $v$, for which Sobolev embedding gives
\[
 \sup_R\|S_R^b v\|_\infty\lesssim\|(1+L_b)^{t/2}v\|_{L^2(g_b)}
 \quad(t>1).
\]
The intersection is therefore a tail event and has probability one
by Kolmogorov's zero-one law. Restriction to rational radii gives joint
measurability. Fubini's theorem now yields
$\mathbb E|K\setminus D_{g_b}(F_\omega,0)|_{g_b}=0$.

For $n>2$ take $g=g_b\oplus g_{\rm flat}$ on
$\mathbb T^2\times\mathbb T^{n-2}$. The identity
$B_R^0(g)(F_\omega\otimes1)=(S_R^b F_\omega)\otimes1$
preserves the relative volume of the divergence set. Choosing the initial two-dimensional neighborhood sufficiently small
ensures that the product metric belongs to the prescribed neighborhood. This proves
Theorem~\ref{ae}(ii).
\end{proof}

\section*{Declaration of AI use}
During the preparation of this manuscript, the authors used ChatGPT to assist with mathematical computations, checking of parts of the proofs, and language editing. The authors take full responsibility for the mathematical arguments and the final content of the manuscript. 

\section*{Acknowledgments}
J. Chen and D. Fan were partially supported by the National Natural Science Foundation of China under Grant No. 12571109 (J. Chen and D. Fan) and Grant No. 12371105 (D. Fan). Additional support was provided  by the National Key R\&D Program of China under Grant No. 2022YFA1005703.


\begingroup
\small
\begin{thebibliography}{99}
\setlength{\itemsep}{0.6pt}\setlength{\parsep}{0pt}
\baselineskip=11.3pt
\bibitem{bhs} D. Beltran, J. Hickman and C.~D. Sogge, Sharp local smoothing estimates for Fourier integral operators, in Geometric Aspects of Harmonic Analysis, Springer INdAM Ser. \textbf{45}, Springer, Cham, 2021, 29--105.

\bibitem{bf} B.~E. Blank and D. Fan, Hardy spaces on compact Lie groups, Ann. Fac. Sci. Toulouse Math. (6) \textbf{6} (1997), no.~3, 429--479.

\bibitem{bo} S. Bochner, Summation of multiple Fourier series by spherical means, Trans. Amer. Math. Soc. \textbf{40} (1936), no.~2, 175--207.

\bibitem{bou} J. Bourgain, Besicovitch type maximal operators and applications to Fourier analysis, Geom. Funct. Anal. \textbf{1} (1991), 147--187.

\bibitem{bg} J. Bourgain and L. Guth, Bounds on oscillatory integral operators based on multilinear estimates, Geom. Funct. Anal. \textbf{21} (2011), 1239--1295.

\bibitem{ch} Y. Canzani and B. Hanin, Scaling limit for the kernel of the spectral projector and remainder estimates in the pointwise Weyl law, Anal. PDE \textbf{8} (2015), no.~7, 1707--1731.

\bibitem{carb} A. Carbery, The boundedness of the maximal Bochner--Riesz operator on $L^4(\mathbb R^2)$, Duke Math. J. \textbf{50} (1983), 409--416.

\bibitem{crv} A. Carbery, J.~L. Rubio de Francia and L. Vega, Almost everywhere summability of Fourier integrals, J. London Math. Soc. (2) \textbf{38} (1988), 513--524.

\bibitem{cso} A. Carbery and F. Soria, Almost-everywhere convergence of Fourier integrals for functions in Sobolev spaces, and an $L^2$-localisation principle, Rev. Mat. Iberoam. \textbf{4} (1988), 319--337.

\bibitem{car} L. Carleson, On convergence and growth of partial sums of Fourier series, Acta Math. \textbf{116} (1966), 135--157.

\bibitem{cjs} L. Carleson and P. Sj\"olin, Oscillatory integrals and a multiplier problem for the disc, Studia Math. \textbf{44} (1972), 287--299.

\bibitem{cgt} J. Cheeger, M. Gromov and M.~E. Taylor, Finite propagation speed, kernel estimates for functions of the Laplace operator, and the geometry of complete Riemannian manifolds, J. Differential Geom. \textbf{17} (1982), no.~1, 15--53.

\bibitem{clsy} P. Chen, S. Lee, A. Sikora and L. Yan, Bounds on the maximal Bochner--Riesz means for elliptic operators, Trans. Amer. Math. Soc. \textbf{373} (2020), no.~6, 3793--3828.

\bibitem{cf} X. Chen and D. Fan, On almost everywhere divergence of Bochner--Riesz means on compact Lie groups, Math. Z. \textbf{289} (2018), 961--981.

\bibitem{cfz} X. Chen, D. Fan and J. Zhang, Almost everywhere divergence of spherical harmonic expansions and equivalence of summation methods, Rev. Mat. Iberoam. \textbf{36} (2020), 1133--1148.

\bibitem{cs} F.~M. Christ and C.~D. Sogge, The weak type $L^1$ convergence of eigenfunction expansions for pseudodifferential operators, Invent. Math. \textbf{94} (1988), 421--453.

\bibitem{cl} J.-L. Clerc, Sommes de Riesz et multiplicateurs sur un groupe de Lie compact, Ann. Inst. Fourier (Grenoble) \textbf{24} (1974), no.~1, 149--172.

\bibitem{clhp} J.-L. Clerc, Bochner--Riesz means of $H^p$ functions $(0<p<1)$ on compact Lie groups, in Non-Commutative Harmonic Analysis and Lie Groups, Lecture Notes in Math. \textbf{1243}, Springer, Berlin, 1987, 86--107.

\bibitem{coi} R.~R. Coifman, A real variable characterization of $H^p$, Studia Math. \textbf{51} (1974), 269--274.

\bibitem{cw} R.~R. Coifman and G.~L. Weiss, Extensions of Hardy spaces and their use in analysis, Bull. Amer. Math. Soc. \textbf{83} (1977), no.~4, 569--645.

\bibitem{col} L. Colzani, Riesz means of eigenfunction expansions of elliptic differential operators on compact manifolds, Rend. Sem. Mat. Fis. Milano \textbf{58} (1988), 149--167.

\bibitem{ctw} L. Colzani, M.~H. Taibleson and G. Weiss, Maximal estimates for Ces\`aro and Riesz means on spheres, Indiana Univ. Math. J. \textbf{33} (1984), no.~6, 873--889.

\bibitem{ct} L. Colzani and G. Travaglini, Estimates for Riesz kernels of eigenfunction expansions of elliptic differential operators on compact manifolds, J. Funct. Anal. \textbf{96} (1991), 1--30.

\bibitem{dl} K. de Leeuw, On $L_p$ multipliers, Ann. of Math. (2) \textbf{81} (1965), 364--379.

\bibitem{ff} C. Fefferman, The multiplier problem for the ball, Ann. of Math. (2) \textbf{94} (1971), 330--336.

\bibitem{ff2} C. Fefferman, A note on spherical summation multipliers, Israel J. Math. \textbf{15} (1973), 44--52.

\bibitem{fs} C. Fefferman and E.~M. Stein, $H^p$ spaces of several variables, Acta Math. \textbf{129} (1972), 137--193.

\bibitem{gw} S. Gan and S. Wu, A weighted decoupling inequality and its application to the maximal Bochner--Riesz problem, J. Funct. Anal. \textbf{289} (2025), no.~3, Paper No.~110943.

\bibitem{heb} W. Hebisch, Almost everywhere summability of eigenfunction expansions associated to elliptic operators, Studia Math. \textbf{96} (1990), 263--275.

\bibitem{hor} L. H\"ormander, The spectral function of an elliptic operator, Acta Math. \textbf{121} (1968), 193--218.

\bibitem{hunt} R.~A. Hunt, On the convergence of Fourier series, in Orthogonal Expansions and Their Continuous Analogues, Southern Illinois University Press, Carbondale, IL, 1968, 235--255.

\bibitem{kt} C.~E. Kenig and P.~A. Tomas, Maximal operators defined by Fourier multipliers, Studia Math. \textbf{68} (1980), 79--83.

\bibitem{lat} R.~H. Latter, A characterization of $H^p(\mathbb R^n)$ in terms of atoms, Studia Math. \textbf{62} (1978), no.~1, 93--101.

\bibitem{lee} S. Lee, Improved bounds for Bochner--Riesz and maximal Bochner--Riesz operators, Duke Math. J. \textbf{122} (2004), 205--232.

\bibitem{lw} X. Li and S. Wu, New estimates of the maximal Bochner--Riesz operator in the plane, Math. Ann. \textbf{378} (2020), 873--890.

\bibitem{lw2} X. Li and S. Wu, On almost everywhere convergence of planar Bochner--Riesz means, preprint, 2026, \href{https://arxiv.org/abs/2407.20887v3}{arXiv:2407.20887v3}.

\bibitem{mea} C. Meaney, On almost-everywhere convergent eigenfunction expansions of the Laplace--Beltrami operator, Math. Proc. Cambridge Philos. Soc. \textbf{92} (1982), 129--131.

\bibitem{sat} S. Sato, Weak type estimates for some maximal operators on the weighted Hardy spaces, Ark. Mat. \textbf{33} (1995), 377--384.

\bibitem{sat2} S. Sato, Divergence of the Bochner--Riesz means in the weighted Hardy spaces, Studia Math. \textbf{118} (1996), no.~3, 261--275.

\bibitem{see} A. Seeger, Endpoint estimates for multiplier transformations on compact manifolds, Indiana Univ. Math. J. \textbf{40} (1991), 471--533.

\bibitem{sjo} P. Sj\"olin, Convolution with oscillating kernels on $H^p$ spaces, J. London Math. Soc. (2) \textbf{23} (1981), no.~3, 441--454.

\bibitem{sogge} C.~D. Sogge, On the convergence of Riesz means on compact manifolds, Ann. of Math. (2) \textbf{126} (1987), 439--447.

\bibitem{cluster} C.~D. Sogge, Concerning the $L^p$ norm of spectral clusters for second-order elliptic operators on compact manifolds, J. Funct. Anal. \textbf{77} (1988), no.~1, 123--138.

\bibitem{sbook} C.~D. Sogge, Fourier Integrals in Classical Analysis, 2nd ed., Cambridge Tracts in Math. \textbf{210}, Cambridge University Press, Cambridge, 2017.

\bibitem{st61} E.~M. Stein, On limits of sequences of operators, Ann. of Math. (2) \textbf{74} (1961), 140--170.

\bibitem{st83} E.~M. Stein, An $H^1$ function with non-summable Fourier expansions, in Harmonic Analysis (Cortona, 1982), Lecture Notes in Math. \textbf{992}, Springer, Berlin, 1983, 193--200.

\bibitem{stw} E.~M. Stein, M.~H. Taibleson and G. Weiss, Weak type estimates for maximal operators on certain $H^p$ classes, Rend. Circ. Mat. Palermo (2) Suppl. \textbf{1} (1981), 81--97.

\bibitem{tao96} T. Tao, Weak-type endpoint bounds for Riesz means, Proc. Amer. Math. Soc. \textbf{124} (1996), 2797--2805.

\bibitem{tao98} T. Tao, The weak-type endpoint Bochner--Riesz conjecture and related topics, Indiana Univ. Math. J. \textbf{47} (1998), 1097--1124.

\bibitem{tao02} T. Tao, On the maximal Bochner--Riesz conjecture in the plane for $p<2$, Trans. Amer. Math. Soc. \textbf{354} (2002), 1947--1959.

\bibitem{zh} C. Zhang, Bochner--Riesz means and the Lusin conjecture on closed manifolds, preprint, 2026, \href{https://arxiv.org/abs/2612.26928v1}{arXiv:2612.26928v1}.

\end{thebibliography}\endgroup
\end{document}